\documentclass[11pt,reqno]{amsart}

\usepackage[margin=1.1in]{geometry}
\usepackage{amsmath,amssymb,amsthm,mathtools,needspace}
\usepackage[hidelinks]{hyperref}

\numberwithin{equation}{section}
\makeatletter
\def\subsection{\@startsection{subsection}{2}%
  \z@{.8\linespacing\@plus.5\linespacing}{.35\linespacing}%
  {\normalfont\bfseries}}
\makeatother

\newtheorem{theorem}{Theorem}[section]
\newtheorem{proposition}[theorem]{Proposition}
\newtheorem{lemma}[theorem]{Lemma}

\theoremstyle{definition}
\newtheorem{definition}[theorem]{Definition}
\newtheorem{example}[theorem]{Example}

\theoremstyle{remark}
\newtheorem{remark}[theorem]{Remark}

\newcommand{\YD}[1]{{}^{#1}_{#1}\mathcal{YD}}
\newcommand{\GKdim}{\operatorname{GKdim}}
\newcommand{\injdim}{\operatorname{injdim}}
\newcommand{\Ext}{\operatorname{Ext}}
\newcommand{\Hom}{\operatorname{Hom}}
\newcommand{\End}{\operatorname{End}}
\newcommand{\op}{\mathrm{op}}
\newcommand{\cop}{\mathrm{cop}}
\newcommand{\im}{\operatorname{im}}
\newcommand{\ev}{\operatorname{ev}}
\newcommand{\coev}{\operatorname{coev}}
\newcommand{\gr}{\operatorname{gr}}
\newcommand{\ad}{\operatorname{ad}}

\title[Bijectivity of the antipode and Gorenstein properties]{Bijectivity of the antipode and Gorenstein properties of noetherian braided Hopf algebras}

\author{Kuok Fai Chao}
\address{Lui Che Woo College, University of Macau, Macau, China}
\email{kchao@um.edu.mo}

\author{Xinan Dai}
\address{College of Future Information and Technology, Fudan University, Shanghai, China}
\address{Shanghai Artificial Intelligence Laboratory, Shanghai, China}
\email{xndai23@m.fudan.edu.cn}

\author{Feng Xu}
\address{College of Future Information and Technology, Fudan University, Shanghai, China}
\email{fengxu@fudan.edu.cn}

\date{December 2026}

\begin{document}

\begin{abstract}
Let $R$ be a braided Hopf algebra in the Yetter--Drinfeld category $\YD{K}$ of a Hopf algebra $K$ over a field $k$. If both regular $R$-modules have finite uniform dimension, then the antipode of $R$ is bijective whenever the antipode of $K$ is bijective or the $K$-action on $R$ is locally finite. Over an arbitrary $K$, the prebraiding on Yetter--Drinfeld modules with locally finite action is invertible, and finite-dimensional Yetter--Drinfeld modules form a rigid braided monoidal category. If the bosonization $R\# K$ is noetherian PI, then $R$ is noetherian PI and Auslander--Gorenstein and satisfies the AS-Gorenstein condition both with respect to the augmentation and in the sense of Wu and Zhang. Its left and right injective dimensions equal $\GKdim_k(R\# K)-\GKdim_k K$. When $K$ is finite-dimensional, it suffices to assume that $R$ is noetherian PI; in this case $R$ is also GK-Cohen--Macaulay on both sides. We also establish Auslander--Gorenstein ascent and descent and Ext degree shifts for smash products with polycyclic-by-finite group algebras and enveloping algebras of finite-dimensional Lie algebras.
\end{abstract}

\maketitle

\section{Introduction}

Skryabin conjectured that the antipode of every noetherian Hopf algebra is bijective and proved injectivity under weak finiteness \cite{Sk06}. Building on homological integrals \cite{LWZ07}, L\"u, Oh, Wang and Yu proved bijectivity for noetherian AS-Gorenstein Hopf algebras \cite[Corollary~0.3]{LOWY18}, and Sciandra recently settled Skryabin's conjecture by proving bijectivity whenever either regular module has finite uniform dimension \cite[Theorem~6.1]{Sc26}.

The Brown--Goodearl question concerns the AS-Gorenstein and Auslander--Gorenstein properties of noetherian Hopf algebras \cite{BG97,Br98,Br26}. Wu and Zhang established these properties and the GK-Cohen--Macaulay property for finitely generated noetherian PI Hopf algebras \cite{WZ03}, and Huang, Tang, Wang and Zhang recently removed the finite-generation hypothesis \cite[Corollary~3.3]{HTWZ26}; dualizing complexes and twisted Hochschild cohomology in this setting were developed by Brown and Zhang \cite{BZ08}.

Braided Hopf algebras in the Yetter--Drinfeld category $\YD{K}$ over a base Hopf algebra $K$ occupy a central position in modern Hopf theory \cite{Maj94,Tak00}. In the lifting method of Andruskiewitsch and Schneider \cite{AS02}, the Hopf algebra associated to the coradical filtration of a pointed Hopf algebra $H$ is a Radford biproduct $\gr H\cong R\# K$ \cite{Rad85}, where $K$ is the group algebra of the group-like elements of $H$ and $R\in\YD{K}$ is a braided Hopf algebra. The braided antipode $S_R$ reverses multiplication and comultiplication via $c_{R,R}$. Unlike in the ordinary case, when $\dim_k K=\infty$ the bosonization $R\# K$ is not noetherian in general, and when $S_K$ is not bijective the canonical prebraiding on $\YD{K}$ need not be invertible (see Proposition~\ref{prop:nonsurjective-antipode}).

We study bijectivity of the antipode and Gorenstein properties of braided Hopf algebras over an arbitrary field $k$. The results allow nonconnected and nonpointed braided Hopf algebras and nonsemisimple bases. Throughout, algebras and modules are unital, unsubscripted tensor products are over $k$, and \emph{noetherian} means both left and right noetherian. Section~\ref{sec:prelim} gives the definitions and homological conventions.

\subsection*{Main results}
Our first theorem establishes a braided analogue of Sciandra's bijectivity theorem \cite{Sc26} under a two-sided finite uniform dimension hypothesis. One part allows arbitrary $K$-actions, and the other imposes no restriction on the base antipode.

\begin{theorem}\label{thm:1.1}
Let $K$ be an ordinary Hopf $k$-algebra and let $R$ be a braided Hopf algebra in $\YD{K}$. Suppose the left and right regular $R$-modules have finite uniform dimension \textup{(}as when $R$ is noetherian\textup{)}. Then $S_R$ is bijective under either of the following conditions.
\begin{enumerate}
\item[\textup{(1)}] The base antipode $S_K$ is bijective.
\item[\textup{(2)}] The $K$-action on $R$ is locally finite.
\end{enumerate}
\end{theorem}

For arbitrary $K$, Lemmas~\ref{lem:3.2} and~\ref{lem:3.3} show that the canonical map $C\otimes X\to X\otimes C$ is invertible for every left $K$-comodule $C$ whenever $X\in\YD{K}$ has locally finite action, and that every finite-dimensional Yetter--Drinfeld module admits both left and right duals; these results supply the categorical input to part~(2). In particular, the $K$-action is locally finite whenever a graded braided Hopf algebra has finite-dimensional $K$-stable homogeneous components, as occurs for post-Nichols algebras \cite[p.~358]{AA17} and braided factors of coradically graded Hopf algebras \cite{AS02} with such a grading.

We then apply homological results on ordinary Hopf algebras and smash products to braided Hopf algebras. The application covers finite-dimensional base Hopf algebras, including nonsemisimple ones in positive characteristic, and identifies the change in injective dimension when the bosonization is noetherian PI.

\begin{samepage}
\begin{theorem}\label{thm:gorenstein-bosonizations}
Let $K$ be an ordinary Hopf $k$-algebra and let $R$ be a braided Hopf algebra in $\YD{K}$.
\begin{enumerate}
\item[\textup{(1)}] If $\dim_k K<\infty$ and $R$ is noetherian PI, then $R$ is Auslander--Gorenstein and GK-Cohen--Macaulay on both sides, and is AS-Gorenstein both with respect to the augmentation and in the sense of Wu and Zhang, with
\begin{equation}\label{eq:1.1}
\injdim_R R=\injdim_{R^{\op}} R=\GKdim_k R.
\end{equation}
\item[\textup{(2)}] If the bosonization $A=R\# K$ is noetherian PI, then $R$ is noetherian PI and Auslander--Gorenstein and satisfies both AS-Gorenstein conditions in part~\textup{(1)}, with
\begin{equation}\label{eq:1.2}
\injdim_R R=\injdim_{R^{\op}} R=\GKdim_k A-\GKdim_k K.
\end{equation}
\end{enumerate}
\end{theorem}
\end{samepage}

Smash products with polycyclic-by-finite group algebras $k\Gamma$ and with enveloping algebras $U(\mathfrak{g})$ of finite-dimensional Lie algebras preserve noetherianity. In both cases $R\# K$ is Auslander--Gorenstein if and only if $R$ is.

\begin{theorem}\label{thm:gorenstein-smash-products}
Let $R$ be a noetherian augmented $k$-algebra equipped with a left action of an ordinary Hopf algebra $K$ making $R$ a $K$-module algebra and preserving its augmentation, and give $A=R\# K$ the augmentation induced by those of $R$ and $K$. Assume either that $K=k\Gamma$ for a polycyclic-by-finite group $\Gamma$ of Hirsch length $c=h(\Gamma)$, or that $K=U(\mathfrak{g})$ for a finite-dimensional Lie algebra $\mathfrak{g}$ of dimension $c=\dim_k\mathfrak{g}$. Then $A$ is noetherian, $A$ is Auslander--Gorenstein if and only if $R$ is Auslander--Gorenstein, and the left and right self-injective dimensions, allowed to be infinite, satisfy
\[
\begin{aligned}
\injdim_R R &\le \injdim_A A\le \injdim_R R+c,\\
\injdim_{R^{\op}} R &\le \injdim_{A^{\op}} A\le \injdim_{R^{\op}} R+c.
\end{aligned}
\]
For every $i\ge 0$, there are $k$-linear isomorphisms
\[
\Ext_A^i(k,A)\cong\Ext_R^{i-c}(k,R),\qquad
\Ext_{A^{\op}}^i(k,A)\cong\Ext_{R^{\op}}^{i-c}(k,R),
\]
where $\Ext^j=0$ for $j<0$. In particular, the AS-Gorenstein condition with respect to the augmentation ascends from $R$ to $A$, with injective dimension increased by $c$.
\end{theorem}

Section~\ref{sec:boundaries} gives examples concerning surjectivity of the antipode and local finiteness of the base action. Proposition~\ref{prop:nonsurjective-antipode} produces, over any base Hopf algebra $K$ with injective nonsurjective antipode, a weakly finite prebraided tensor Hopf algebra $T_k(K_{\ad})$ whose antipode is injective and nonsurjective. Proposition~\ref{prop:heisenberg} exhibits a noetherian braided Hopf algebra of GK dimension~$4$ that is AS-Gorenstein with respect to the augmentation and Auslander--Gorenstein, with nontrivial braiding and an infinite-dimensional cyclic $K$-submodule. Example~\ref{ex:pi-bosonization} combines nontrivial braiding and an infinite-dimensional cyclic $K$-submodule with a noetherian PI bosonization, so Theorem~\ref{thm:gorenstein-bosonizations}(2) applies.

\subsection*{Overview of the methods}
Theorem~\ref{thm:1.1}(1) treats arbitrary $K$-actions with bijective $S_K$. We start with finite-dimensional subcoalgebras stable under the coaction and use the twist $\theta_X(x)=\sum S_K(x_{-1})\cdot x_0$, which relates the braiding $c_{X,Y}$ to the inverse braiding $c_{Y,X}^{-1}$ via \eqref{eq:3.2} and converts the braided anti-multiplicative identity of $S_R$ into one governed by the inverse braiding. Consequently, any right $B$-module with a $K$-colinear action, where $B=S_R(R)$, acquires a left $T$-module structure, where $T$ has the same underlying algebra as $R$, allowing us to extract common right denominators using only finite-dimensional subcoalgebras that are $K$-subcomodules.

For part~(2), Lemma~\ref{lem:3.2} shows that local finiteness of the $K$-action on $X$ makes each prebraiding map $\gamma_{C,X}\colon C\otimes X\to X\otimes C$ bijective for arbitrary $S_K$. We apply Skryabin's theorem to the ordinary Hopf algebra $\bar K=K/J$, which is residually finite-dimensional. Injectivity of $S_{\bar K}$ yields injectivity of the antipode of the weakly finite braided tensor Hopf algebra $T_k(Y)$. Its restriction in degree~$2$ gives injectivity of the prebraiding maps, which are bijective on finite-dimensional pieces. Lemma~\ref{lem:3.3} then uses these inverses to construct both duals of each finite-dimensional object in the locally finite subcategory.

In the proof of Theorem~\ref{thm:gorenstein-bosonizations}(2), when $\dim_k K=\infty$, the bosonization $A=R\# K$ has infinite rank as a left $R$-module, so induction does not preserve finite-dimensionality. Le Meur's smash product spectral sequence \cite[Sections~9.2.1--9.2.2]{LM19} identifies the degree shift $c=\GKdim_k K$. We use it to compare the homological dimensions of $A$ and $R$ and to analyze the two AS-Gorenstein conditions for $R$. This argument allows arbitrary $K$-actions.

\subsection*{Relation to previous work}
For finite-dimensional rigid braided Hopf algebras, bijectivity of the antipode is due to Takeuchi \cite{Tak00}. For ordinary Hopf algebras, Skryabin proved injectivity of the antipode under weak finiteness \cite[Theorem~A(i)]{Sk06}, and Sciandra proved bijectivity when the left or right regular module has finite uniform dimension \cite[Theorem~6.1]{Sc26}. Theorem~\ref{thm:1.1} gives bijectivity when the left and right regular $R$-modules have finite uniform dimension and either $S_K$ is bijective or the $K$-action is locally finite.

Wu and Zhu proved AS-Gorensteinness for finitely generated noetherian PI braided Hopf algebras through their theorem on quantum homogeneous spaces \cite{WZ26}. For connected noetherian PI braided Hopf algebras, the finite-generation hypothesis in their application follows from Jia and Zhang \cite[Theorem~5.1(b)]{JZ26}. Liu and Wu proved descent of the Auslander--Gorenstein property to quantum homogeneous spaces \cite[Proposition~2.3]{LW12}.

Zhu established an ascent theorem for faithfully flat $H$-Galois extensions $B\subseteq D$ with coinvariant algebra $B$ and finitely generated noetherian PI total algebra $D$ \cite[Theorems~0.2 and~2.11]{Zhu25}. If $B$ is AS-Gorenstein with respect to finite-dimensional modules, in the sense of \cite[Definition~2.1]{Zhu25}, then so is $D$. When $H$ is also AS-Gorenstein of dimension $d_H$ in the sense of \cite[Definition~2.2]{Zhu25}, which assumes bijective antipode and a resolution of the trivial module by finitely generated projectives, Zhu's formula is $\injdim_{D^{\op}}D=\injdim_{B^{\op}}B+d_H$. Theorem~\ref{thm:gorenstein-bosonizations}(2) concerns descent from the noetherian PI bosonization $A=R\#K$ to $R$. It gives both AS-Gorenstein conditions and identifies the dimensions on both sides as $\GKdim_k A-\GKdim_k K$, using the ordinary PI Hopf algebra results \cite{HTWZ26,WZ03} and Le Meur's spectral sequence \cite{LM19}. The finite-dimensional base case also gives GK-Cohen--Macaulayness by comparison of grades and growth.

Theorem~\ref{thm:gorenstein-smash-products} applies Le Meur's general spectral sequence \cite[Sections~9.2.1--9.2.2]{LM19} with the homological properties of the two base Hopf algebras \cite[Theorem~3.4]{Br26}. The ring-theoretic steps use the results of Ekstr\"om for skew polynomial extensions \cite{Ek89}, Ajitabh, Smith and Zhang for Ore localizations \cite{ASZ99}, Levasseur for filtered rings \cite{Lev92}, and Yi for finite group gradings \cite[Proposition~3.9]{Yi95}.

\subsection*{Organization of the paper}
Section~\ref{sec:prelim} gives the conventions and proves injectivity of the antipode under weak finiteness. Section~\ref{sec:antipode} proves bijectivity using transport of module structures and develops duality for finite-dimensional objects under locally finite actions. Section~\ref{sec:homological} proves the Gorenstein results for bosonizations and smash products. Section~\ref{sec:boundaries} gives examples and states two open questions.

\section{Preliminaries and injectivity of the antipode}\label{sec:prelim}

After fixing our ring-theoretic, categorical and homological conventions, we construct finite-dimensional subcoalgebras that are $K$-subcomodules and the residually finite-dimensional Hopf quotient of $K$, and prove injectivity of the antipode under weak finiteness in $\YD{K}$.

\subsection{Ring-theoretic and categorical conventions}

A $k$-algebra is \emph{PI} if it satisfies a polynomial identity. A \emph{finite module} means a finitely generated module. Let $R^{\op}$ denote the opposite ring of $R$. For a bialgebra $H$, $H^{\cop}$ has reversed coproduct, and $H^{\op,\cop}$ has both multiplication and coproduct reversed. Unless otherwise stated, modules are left modules, and right $R$-modules are identified with left $R^{\op}$-modules. A submodule $N\subseteq M$ is \emph{essential} if $N\cap L\ne 0$ for every nonzero submodule $L\subseteq M$. A module $M$ has \emph{finite uniform dimension} if it contains no infinite direct sum of nonzero submodules; in such a module, every injective endomorphism has essential image. A ring $R$ is \emph{weakly finite} if for every $n\ge 1$ and $A,B\in M_n(R)$, the relation $AB=I_n$ implies $BA=I_n$, where $I_n$ denotes the $n\times n$ identity matrix. Every ring whose left or right regular module has finite uniform dimension (in particular, every one-sided noetherian ring) is weakly finite.

Let $K$ be an ordinary Hopf $k$-algebra with coproduct $\Delta_K$, counit $\varepsilon_K$ and antipode $S_K$, using Sweedler notation $\Delta_K(h)=\sum h_1\otimes h_2$. We write $\mathrm{id}_X$ for the identity map on $X$, or simply $1$ in a tensor product of maps when the domain is clear.

\begin{definition}\label{def:2.1}
A \emph{left-left Yetter--Drinfeld module} $X\in\YD{K}$ is a $k$-vector space equipped with a left $K$-module action $(h,x)\mapsto h\cdot x$ and a left $K$-comodule coaction $\rho_X(x)=\sum x_{-1}\otimes x_0\in K\otimes X$ satisfying
\begin{equation}\label{eq:yd-compat}
\sum (h_1\cdot x)_{-1}h_2\otimes (h_1\cdot x)_0 = \sum h_1 x_{-1}\otimes (h_2\cdot x_0)
\qquad (h\in K,\ x\in X).
\end{equation}
The \emph{canonical prebraiding} on $\YD{K}$ is the $\YD{K}$-morphism
\[
c_{X,Y}\colon X\otimes Y\longrightarrow Y\otimes X,\qquad c_{X,Y}(x\otimes y)=\sum (x_{-1}\cdot y)\otimes x_0.
\]
When $S_K$ is bijective, $c_{X,Y}$ is invertible with inverse $c_{X,Y}^{-1}(y\otimes x)=\sum x_0\otimes S_K^{-1}(x_{-1})\cdot y$, making $\YD{K}$ a braided monoidal category. The $K$-action on $X$ is \emph{locally finite} if $\dim_k(K\cdot x)<\infty$ for every $x\in X$. Throughout this paper, we use the term \emph{braided Hopf algebra} in the broader sense of a Hopf algebra object in a prebraided monoidal category, without requiring the prebraiding to be invertible. Thus a braided Hopf algebra $R\in\YD{K}$ is a Hopf algebra object in $\YD{K}$ with its canonical prebraiding \cite{Maj94,Tak00}, with multiplication $m_R$, coproduct $\Delta_R$, counit $\varepsilon_R$, augmentation ideal $R^+=\ker\varepsilon_R$ and antipode $S_R$.
\end{definition}

We use $\Delta_R(x)=\sum x_1\otimes x_2$ for the coproduct of $R$. For a subcoalgebra $C\subseteq R$, $\Delta_C$ and $\varepsilon_C$ are the restrictions of the coproduct and counit to $C$. For a left $K$-comodule $X$, we write $\sum x_{-1,1}\otimes x_{-1,2}\otimes x_0$ for $(\Delta_K\otimes 1)\rho_X(x)$. For mixed coproduct and coaction indices, we use
\begin{align*}
(1\otimes\rho_R)\Delta_R(x)&=\sum x_1\otimes x_{2,-1}\otimes x_{2,0},\\
(\rho_R\otimes\rho_R)\Delta_R(x)&=\sum x_{1,-1}\otimes x_{1,0}\otimes x_{2,-1}\otimes x_{2,0}.
\end{align*}
For $f,g\in\Hom_k(C,R)$, their convolution is $(f*g)(x)=\sum f(x_1)g(x_2)$, using the coproduct of $C$.

We use $X^*=\Hom_k(X,k)$ for the linear dual of a vector space. In a monoidal category $\mathcal{C}$ with unit object $k$, a \emph{right dual} of an object $X$ is an object $V$ with morphisms $\ev\colon X\otimes V\to k$ and $\coev\colon k\to V\otimes X$ satisfying the zig-zag identities $(\ev\otimes 1)(1\otimes\coev)=\mathrm{id}_X$ and $(1\otimes\ev)(\coev\otimes 1)=\mathrm{id}_V$; a \emph{left dual} of $X$ is an object $V$ with morphisms $\ev_L\colon V\otimes X\to k$ and $\coev_L\colon k\to X\otimes V$ satisfying $(1\otimes\ev_L)(\coev_L\otimes 1)=\mathrm{id}_X$ and $(\ev_L\otimes 1)(1\otimes\coev_L)=\mathrm{id}_V$. We write $X^\vee$ and ${}^\vee X$ for categorical right and left duals, respectively, whenever they exist. When a categorical dual is realized on the linear dual $X^*$, we specify the relevant structure.

For any braided Hopf algebra $R\in\YD{K}$, the \emph{Radford bosonization} (biproduct) $A=R\# K$ \cite{Rad85} is the ordinary Hopf algebra on $R\otimes K$ with structure maps
\begin{align*}
(r\# h)(s\# g) &= \sum r(h_1\cdot s)\# h_2 g, &
\Delta_A(r\# h) &= \sum (r_1\# r_{2,-1}h_1)\otimes (r_{2,0}\# h_2), \\
\varepsilon_A(r\# h) &= \varepsilon_R(r)\varepsilon_K(h), &
S_A(r\# h) &= \sum (1\# S_K(r_{-1}h))(S_R(r_0)\# 1).
\end{align*}
These formulas define an ordinary Hopf algebra for every base Hopf algebra $K$. The expression $r\# h=(r\# 1)(1\# h)$ identifies $A$ with $R\otimes K$ as a left $R$-module, so $A$ is free on the left. More generally, for any left $K$-module algebra $R$, the \emph{smash product} $A=R\# K$ is defined by the same multiplication formula. When $S_K$ is bijective, $A$ is also free as a right $R$-module via the right $R$-module isomorphism $K\otimes R\to A$ given by $h\otimes r\mapsto (1\# h)(r\# 1)$, whose inverse is $r\# h\mapsto \sum h_2\otimes S_K^{-1}(h_1)\cdot r$. Choosing a $k$-linear functional $\lambda\colon K\to k$ with $\lambda(1)=1$ yields separate left and right $R$-module splittings of $R\hookrightarrow A$; in particular, $A$ is faithfully flat on both sides over $R$.

For every prebraided Hopf algebra $R\in\YD{K}$, convolution on $R\otimes R$ gives the braided anti-multiplicative and anti-comultiplicative identities
\[
S_R m_R = m_R(S_R\otimes S_R)c_{R,R},\qquad \Delta_R S_R = c_{R,R}(S_R\otimes S_R)\Delta_R.
\]

\subsection{Homological dimensions and Gorenstein conditions}

Let $\injdim_R M$ denote the injective dimension of a left $R$-module $M$, and $\injdim_{R^{\op}} N$ that of a right $R$-module $N$. For a left $R$-module $M$, $\Ext_R^i(M,R)$ is a right $R$-module via right multiplication on $R$, and symmetrically $\Ext_{R^{\op}}^i(N,R)$ is a left $R$-module for a right $R$-module $N$. The \emph{grade} of $M$ is
\[
j_R(M)=\inf\{i\ge 0 : \Ext_R^i(M,R)\ne 0\}\qquad (\inf\emptyset = +\infty),
\]
with $j_{R^{\op}}(N)$ defined analogously on the right. When the ring and the side of a module are clear from the context, we omit the ring subscript from $\Ext$; for right $R$-modules, $\Ext_{R^{\op}}$ is understood. Let $\GKdim_k$ denote Gelfand--Kirillov dimension over $k$, with the convention $\GKdim_k 0=-\infty$.

\Needspace{5\baselineskip}
\begin{definition}\label{def:2.2}
Let $R$ be a noetherian $k$-algebra.
\begin{enumerate}
\item[\textup{(1)}] $R$ satisfies the \emph{Auslander condition} if, for every finitely generated left $R$-module $M$, every $i\ge 0$ and every right $R$-submodule $N\subseteq \Ext_R^i(M,R)$, one has $j_{R^{\op}}(N)\ge i$, together with the symmetric right-module condition. It is \emph{Auslander--Gorenstein} (AG) if it satisfies the Auslander condition and $\injdim_R R,\injdim_{R^{\op}} R<\infty$.
\item[\textup{(2)}] Let $\varepsilon_R\colon R\to k$ be an augmentation, and write $R^+=\ker\varepsilon_R$. The quotient $R/R^+\cong k$ defines the trivial left and right $R$-modules. Then $R$ is \emph{AS-Gorenstein with respect to the augmentation} (of dimension $d$) \cite[Section~1]{LWZ07} if $\injdim_R R=\injdim_{R^{\op}} R=d<\infty$ and
\[
\Ext_R^i(k,R)\cong \Ext_{R^{\op}}^i(k,R)\cong
\begin{cases}
k & i=d,\\
0 & i\ne d,
\end{cases}
\]
as $k$-vector spaces.
\item[\textup{(3)}] When $R$ is PI, $R$ is \emph{AS-Gorenstein in the sense of Wu and Zhang} (of dimension $d$) \cite[Definition~3.1]{WZ03} if $\injdim_R R=\injdim_{R^{\op}} R=d<\infty$ and for every simple left or right $R$-module $S$, $\Ext^i(S,R)=0$ for all $i\ne d$ and $\Ext^d(S,R)$ is a simple module on the opposite side.
\item[\textup{(4)}] When $\GKdim_k R<\infty$, $R$ is \emph{GK-Cohen--Macaulay} if $j_R(M)+\GKdim_k M=\GKdim_k R$ for every nonzero finitely generated left $R$-module $M$, and symmetrically on the right.
\end{enumerate}
\end{definition}

\subsection{Finite-dimensional subcoalgebras, residually finite-dimensional quotients and injectivity of the antipode}

Our starting point for proving injectivity of the antipode is Skryabin's theorem for ordinary Hopf algebras.

\begin{theorem}[Skryabin {\cite[Theorem~A(i)]{Sk06}}]\label{thm:2.3}
Every weakly finite ordinary Hopf algebra over an arbitrary field has an injective antipode.
\end{theorem}

The fundamental theorem of coalgebras is compatible with the $K$-comodule structure of $R\in\YD{K}$, and under local finiteness with the $K$-action as well.

\begin{lemma}\label{lem:2.4}
Let $R$ be a braided Hopf algebra in $\YD{K}$. Every finite subset of $R$ is contained in a finite-dimensional subcoalgebra $C\subset R$ that is a $K$-subcomodule. If the $K$-action on $R$ is locally finite, then every finite subset of $R$ is contained in a finite-dimensional subcoalgebra of $R$ in $\YD{K}$.
\end{lemma}

\begin{proof}
By the fundamental theorem of coalgebras, the finite subset lies in a finite-dimensional subcoalgebra $C_0\subset R$. Let $C$ be the span of all $(\lambda\otimes 1)\rho_R(x)$ for $x\in C_0$ and $\lambda\in K^*$. Then $C$ is finite-dimensional, and coassociativity of $\rho_R$ makes $C$ a $K$-subcomodule. For $x\in C_0$ and $\lambda\in K^*$, colinearity of $\Delta_R$ yields
\[
\Delta_R\bigl((\lambda\otimes 1)\rho_R(x)\bigr)
=\sum \lambda(x_{1,-1}x_{2,-1})\,x_{1,0}\otimes x_{2,0}\in C\otimes C,
\]
so $C$ is a subcoalgebra of $R$. If the $K$-action is locally finite, then $K\cdot C$ is finite-dimensional, remains a subcoalgebra by $K$-linearity of $\Delta_R$, and remains a $K$-subcomodule by \eqref{eq:yd-compat}.
\end{proof}

A locally finite $K$-action on a Yetter--Drinfeld module descends to the quotient $\bar K=K/J$, where $J$ is the intersection of the kernels of finite-dimensional representations. The induced $\bar K$-coaction preserves the prebraiding, and the quotient has an injective antipode.

\begin{lemma}\label{lem:2.5}
Let $K$ be an ordinary Hopf $k$-algebra and let $J\subseteq K$ be the intersection of the kernels of all finite-dimensional $k$-representations of $K$. Then $J$ is a Hopf ideal of $K$, the residually finite-dimensional quotient $\bar K=K/J$ is weakly finite, and $S_{\bar K}$ is injective. Moreover, if $X\in\YD{K}$ has locally finite $K$-action, then $J\cdot X=0$ and the Yetter--Drinfeld structure of $X$ descends to $\YD{\bar K}$ with the same underlying vector space. The prebraiding maps between locally finite objects are unchanged. In particular, if $X=R$ is a braided Hopf algebra, its algebra, coalgebra and antipode maps are unchanged.
\end{lemma}

\begin{proof}
Clearly $J$ is an ideal contained in $\ker\varepsilon_K$ via the trivial representation. Put $\pi\colon K\to\bar K=K/J$. Since finite-dimensional representations of $\bar K$ separate points, for each finite-dimensional subspace of $\bar K$, a finite direct sum of such representations is injective on that subspace. If $(\pi\otimes\pi)\Delta_K(x)\ne 0$, taking finite-dimensional representations detecting the two finite-dimensional coefficient spaces and forming their tensor product gives a finite-dimensional representation of $K$ that sends $x$ to a nonzero matrix; hence $J$ is a coideal. The linear dual of any finite-dimensional left $K$-module is again a finite-dimensional left $K$-module via $S_K$, so $S_K(J)\subseteq J$. Thus $J$ is a Hopf ideal.

Since $\bar K$ embeds in a direct product of finite matrix algebras over $k$, it is weakly finite, so $S_{\bar K}$ is injective by Theorem~\ref{thm:2.3}. If the $K$-action on $X$ is locally finite, every $x\in X$ lies in the finite-dimensional $K$-module $K\cdot x$, forcing $J\cdot X=0$. Postcomposing $\rho_X$ with $\pi\otimes 1$ yields a left $\bar K$-coaction satisfying \eqref{eq:yd-compat}. For locally finite objects $X,Y$, the descended prebraiding is given by $c_{X,Y}(x\otimes y)=\sum (\pi(x_{-1})\cdot y)\otimes x_0$, which agrees with the original map. When $X=R$ is a braided Hopf algebra, its structure maps remain morphisms after descent, and its Hopf algebra identities are unchanged.
\end{proof}

We now lift Theorem~\ref{thm:2.3} to $\YD{K}$. For injective $S_K$, the proof of part~(2) identifies the kernel of the antipode in $R\# K$ and projects its coideal structure to $\ker S_R$.

\begin{proposition}\label{prop:2.6}
Let $R$ be a braided Hopf algebra in $\YD{K}$ whose underlying ring is weakly finite.
\begin{enumerate}
\item[\textup{(1)}] If $c_{R,R}$ is injective \textup{(}in particular, if $S_K$ is bijective\textup{)}, then $S_R$ is injective.
\item[\textup{(2)}] If $S_K$ is injective \textup{(}for a general prebraiding $c_{R,R}$\textup{)}, then both $S_R$ and the bosonization antipode $S_{R\# K}$ are injective.
\end{enumerate}
\end{proposition}

\begin{proof}
Put $I=\ker S_R$. We first show that $I$ is a coideal of the underlying coalgebra of $R$ with $\varepsilon_R(I)=0$. In case~(1), the braided anti-comultiplicative identity $\Delta_R S_R = c_{R,R}(S_R\otimes S_R)\Delta_R$ and injectivity of $c_{R,R}$ give $(S_R\otimes S_R)\Delta_R(I)=0$, so $\Delta_R(I)\subseteq I\otimes R+R\otimes I$.

In case~\textup{(2)}, put $A=R\# K$. Because $S_R$ is $K$-colinear, $I$ is a $K$-subcomodule. Radford's formula for $S_A$ factors through the maps
\[
\begin{aligned}
F\colon R\otimes K&\longrightarrow K\otimes R,
&F(r\otimes h)&=\sum r_{-1}h\otimes r_0,\\
j\colon S_K(K)\otimes R&\longrightarrow R\otimes S_K(K),
&j(a\otimes v)&=\sum (a_1\cdot v)\otimes a_2.
\end{aligned}
\]
Here $F$ records the coaction and $j$ writes $(1\# a)(v\# 1)$ in the left $R$-module decomposition of $A$. Under the identification $A=R\otimes K$, the factorization is $S_A=j(S_K\otimes S_R)F$. Define $G\colon K\otimes R\to K\otimes R$ by $G(a\otimes b)=\sum a b_{-1}\otimes b_0$. Then
\[
G(S_K\otimes 1)F(r\otimes h)=\sum S_K(h)S_K(r_{-1,1})r_{-1,2}\otimes r_0 = S_K(h)\otimes r,
\]
so $(S_K\otimes 1)F$ is injective; the same identity on $R/I$ shows $F_{R/I}\colon (R/I)\otimes K\to K\otimes(R/I)$ is injective. The map $j$ has inverse $v\otimes S_K(h)\mapsto\sum S_K(h_1)\otimes (h_2\cdot v)$. This is well-defined because $S_K$ is injective. The two composites reduce to the identity by anti-comultiplicativity of $S_K$ and the two antipode identities of $K$. The factorization now gives $S_A=j(S_K\otimes\bar S_R)F_{R/I}(q\otimes 1)$, where $q\colon R\to R/I$ is the quotient and $\bar S_R\colon R/I\hookrightarrow R$ is induced by $S_R$. Hence $\ker S_A=I\otimes K$. Since $A$ is an ordinary Hopf algebra, $\ker S_A$ is a coideal of $A$. The map $P\colon A\to R$, $r\# h\mapsto r\varepsilon_K(h)$, is a surjective coalgebra map sending $\ker S_A$ onto $I$; thus $I$ is a coideal of the underlying coalgebra of $R$ with $\varepsilon_R(I)=0$.

We now deduce $I=0$ from weak finiteness of $R$, adapting Skryabin's argument using comodule matrices \cite[pp.~625--627]{Sk06}. Let $U$ be an $n$-dimensional right comodule over the coalgebra $R$ with coefficient matrix $C=(c_{ij})\in M_n(R)$ satisfying $\Delta_R(c_{ij})=\sum_a c_{ia}\otimes c_{aj}$ and $\varepsilon_R(c_{ij})=\delta_{ij}$. Applying the antipode identities entrywise gives $C\,S_R(C)=I_n$ and $S_R(C)\,C=I_n$ in $M_n(R)$ purely from the convolution axioms. If an $r$-dimensional subspace $W\subseteq U$ is a subcomodule modulo $I$, then in a basis extending a basis of $W$ the lower-left block $C_{21}$ has entries in $I$, so $S_R(C_{21})=0$. The left blocks of $C\,S_R(C)=I_n$ give $C_{11}S_R(C_{11})=I_r$ and $C_{21}S_R(C_{11})=0$. Weak finiteness of $R$ makes $S_R(C_{11})$ invertible, forcing $C_{21}=0$; thus $W$ is already an $R$-subcomodule.

For any $u\in I$, choose a finite-dimensional subcoalgebra $E\subset R$ containing $u$ and view $E$ as a right comodule over the coalgebra $R$. Because $I$ is a coideal, $E\cap I$ is a subcomodule modulo $I$, hence $\Delta_R(E\cap I)\subseteq (E\cap I)\otimes R$. Applying $\varepsilon_R\otimes 1$ yields $E\cap I=0$ since $\varepsilon_R(I)=0$. Thus $I=0$, so $S_R$ is injective (and in case~(2), $\ker S_A=0$).
\end{proof}

\section{Bijectivity of the antipode}\label{sec:antipode}

The strategy behind both parts of Theorem~\ref{thm:1.1} is a braided version of reconstruction from common denominators. Given a finite-dimensional subcoalgebra $C\subset R$, we seek a nonzero ideal of common denominators inside $B=S_R(R)$ that is simultaneously a one-sided coideal; repeating the construction inside $B_2=S_R^2(R)$ produces an element of counit~$1$ in the intersection of the denominator ideal with $B_2$, and the braided anti-comultiplicative identity forces $1$ into the denominator ideal. The two parts of the proof use different transports of the free modules built from duals of $C$.

\subsection{Transport of module structures when \texorpdfstring{$S_K$ is bijective}{the base antipode is bijective}}

For arbitrary $K$-actions, every finite subset of $R$ lies in a finite-dimensional subcoalgebra that is a $K$-subcomodule (Lemma~\ref{lem:2.4}). Proposition~\ref{prop:heisenberg} gives an element generating an infinite-dimensional $K$-submodule. To transport a right $B$-module $M$, where $B=S_R(R)$, with a $K$-colinear action to a left $T$-module, we use the twisted object $T=R^{(2)}$ defined in Lemma~\ref{lem:3.1}, which has the same underlying algebra as $R$. The left $K$-coaction on $M$ gives a prebraiding map $M\otimes T\to T\otimes M$, whose inverse gives the direction needed for the left action. The twist $\theta_X$ relates $c_{X,Y}$ to $c_{Y,X}^{-1}$ via \eqref{eq:3.2} and converts the braided anti-multiplicative identity for $S_R$ into the form involving $c_{B,B}^{-1}$ used in the transport.

\begin{lemma}\label{lem:3.1}
Let $K$ be an ordinary Hopf algebra with bijective antipode $S_K$, and let $R\in\YD{K}$ be a braided Hopf algebra with injective antipode $s=S_R$. Put $B=s(R)$ and $B_2=s^2(R)$.
\begin{enumerate}
\item[\textup{(1)}] For every $X\in\YD{K}$, the map $\theta_X\colon X\to X$, $\theta_X(x)=\sum S_K(x_{-1})\cdot x_0$, is a $k$-linear automorphism with inverse $x\mapsto\sum S_K^{-2}(x_{-1})\cdot x_0$. The family $\theta_X$ is natural in $X\in\YD{K}$ as a $k$-linear map and satisfies
\begin{equation}\label{eq:3.1}
\theta_X(h\cdot x)=S_K^2(h)\cdot \theta_X(x),\qquad
\rho_X(\theta_X(x))=\sum S_K^2(x_{-1})\otimes \theta_X(x_0),
\end{equation}
\begin{equation}\label{eq:3.2}
\theta_{Y\otimes X}\circ c_{X,Y}=c_{Y,X}^{-1}\circ(\theta_X\otimes\theta_Y).
\end{equation}
\item[\textup{(2)}] Let $T=R^{(2)}$ be $R$ with the same underlying algebra, coaction $(S_K^2\otimes 1)\rho_R$ and action $h\bullet x=S_K^{-2}(h)\cdot x$. Then $f=\theta_B\circ s\colon T\to B$ is an isomorphism of Yetter--Drinfeld modules satisfying
\begin{equation}\label{eq:3.3}
f\,m_T = m_B\, c_{B,B}^{-1}(f\otimes f),
\end{equation}
and $\theta_{B_2}\circ s^2\colon R\to B_2$ is an isomorphism of $k$-algebras.
\item[\textup{(3)}] For any left $K$-comodule $M$, let $\tau_M\colon T\otimes M\to M\otimes T$ be the inverse of the prebraiding map $\gamma_{M,T}(m\otimes x)=\sum (m_{-1}\bullet x)\otimes m_0$. Equip $M$ with a $K$-colinear right $B$-module action $\mu_M\colon M\otimes B\to M$. Then
\begin{equation}\label{eq:3.4}
T\otimes M \xrightarrow{\ \tau_M\ } M\otimes T \xrightarrow{\ 1\otimes f\ } M\otimes B \xrightarrow{\ \mu_M\ } M
\end{equation}
defines a left $T$-module structure on $M$ making every $K$-colinear right $B$-linear map left $T$-linear. When $M=V\otimes B$ for a finite-dimensional left $K$-comodule $V$ with right regular $B$-action, the transported left $T$-module $M$ is free of finite rank.
\end{enumerate}
\end{lemma}

\begin{proof}
(1) The compatibility condition \eqref{eq:yd-compat} gives
$\rho_X(h\cdot x)=\sum h_1 x_{-1}S_K(h_3)\otimes(h_2\cdot x_0)$. Hence
\begin{align*}
\theta_X(h\cdot x)
 &=\sum S_K^2(h_3)S_K(x_{-1})S_K(h_1)h_2\cdot x_0
 =S_K^2(h)\cdot\theta_X(x),\\
\rho_X(\theta_X(x))
 &=\sum S_K(h_3)h_4S_K^2(h_1)\otimes (S_K(h_2)\cdot x_0)
 =\sum S_K^2(x_{-1})\otimes\theta_X(x_0),
\end{align*}
where $\sum h\otimes x_0=\rho_X(x)$ in the second line. For
$\psi_X(x)=\sum S_K^{-2}(x_{-1})\cdot x_0$, the action identity gives
$\theta_X\psi_X(x)=\sum h_1S_K(h_2)\cdot x_0=x$. The coaction identity
gives $\psi_X\theta_X(x)=\sum h_1S_K(h_2)\cdot x_0=x$.
Naturality follows from the definition of $\theta_X$. For \eqref{eq:3.2}, write $\rho_X(x)=\sum h\otimes x_0$ and $\rho_Y(y)=\sum l\otimes y_0$. The tensor coaction on $h\cdot y\otimes x_0$ simplifies to $\sum h_1 l\otimes (h_2\cdot y_0)\otimes x_0$, so applying $\theta_{Y\otimes X}$ gives $\sum S_K(l_2)\cdot y_0\otimes (S_K(l_1)S_K(h))\cdot x_0$, which matches $c_{Y,X}^{-1}(\theta_X(x)\otimes\theta_Y(y))$ by \eqref{eq:3.1}.

(2) The action $h\bullet x=S_K^{-2}(h)\cdot x$ and the coaction $(S_K^2\otimes 1)\rho_R$ are obtained by twisting by the Hopf automorphism $S_K^{-2}$. They preserve the algebra structure. By \eqref{eq:3.1}, $f=\theta_B\circ s\colon T\to B$ intertwines this action and coaction with those of $B$, so it is an isomorphism of Yetter--Drinfeld modules. Applying \eqref{eq:3.2} to $s\,m_R=m_R(s\otimes s)c_{R,R}$ yields \eqref{eq:3.3}. For $c_2=c_{B_2,B_2}$, equation~\eqref{eq:3.1} implies that $\theta_{B_2}\otimes\theta_{B_2}$ commutes with $c_2$. Consequently \eqref{eq:3.2} gives $\theta_{B_2\otimes B_2}c_2^2=\theta_{B_2}\otimes\theta_{B_2}$. Naturality of $\theta$ for $m_{B_2}$ and the identity $s^2m_R=m_{B_2}c_2^2(s^2\otimes s^2)$ now show that $\theta_{B_2}\circ s^2\colon R\to B_2$ is an isomorphism of $k$-algebras.

(3) The prebraiding map $\gamma_{M,T}$ is $K$-colinear and bijective with inverse $x\otimes m\mapsto \sum m_0\otimes S_K^{-1}(m_{-1})\bullet x$. Associativity of \eqref{eq:3.4} follows from naturality of $\tau$, the hexagon axioms and \eqref{eq:3.3}; naturality of $\tau$ makes every $K$-colinear right $B$-linear map left $T$-linear. When $M=V\otimes B$ with right regular $B$-action, the bijection $(1\otimes f)\tau_V\colon T\otimes V\to V\otimes B$ intertwines the free left $T$-action on $T\otimes V$ with \eqref{eq:3.4}, making $V\otimes B$ a finitely generated free left $T$-module.
\end{proof}

Using Lemma~\ref{lem:3.1} and finite-dimensional subcoalgebras that are $K$-subcomodules, we now prove Theorem~\ref{thm:1.1}(1).

\begin{proof}[Proof of Theorem~\ref{thm:1.1}(1)]
Write $s=S_R$. By Proposition~\ref{prop:2.6}(1), $s$ is injective. Put $B=s(R)$ and $B_2=s^2(R)$. The braided antipode identities and naturality of the braiding make them subalgebras and subcoalgebras in $\YD{K}$. By Lemma~\ref{lem:3.1}(2), $B_2\cong R$ as algebras, so $(B_2)_{B_2}$ has finite uniform dimension.

Let $C\subset R$ be a nonzero finite-dimensional subcoalgebra and a $K$-subcomodule (Lemma~\ref{lem:2.4}), and fix a basis $\{e_j\}$ of $C$ with $\rho_C(e_j)=\sum_i a_{ji}\otimes e_i$. Let $V=C^\vee$ be the right dual of $C$ in left $K$-comodules, realized on $C^*$ (with dual basis $\{v_i\}$ and coaction $\rho_V(v_i)=\sum_j S_K(a_{ji})\otimes v_j$), and let $W=V^\vee$ be the right dual of $V$, realized on $V^*$ (with dual basis $\{w_i\}$ and $K$-colinear coevaluation $1\mapsto\sum_i w_i\otimes v_i\in W\otimes V$). On $V\otimes B\cong\Hom_k(C,B)$ (via $(v\otimes b)(x)=v(x)b$), the map
\[
\Theta(g)(x)=\sum s(x_1)\,g(x_2)
\]
is right $B$-linear. To check colinearity, use the right-dual adjunction for $C\otimes-$ in the category of left $K$-comodules. The adjunct of $\Theta$ is the composite
\[
C\otimes V\otimes B \xrightarrow{\Delta_C\otimes 1\otimes 1}
 C\otimes C\otimes V\otimes B
 \xrightarrow{s|_C\otimes\ev\otimes 1} B\otimes B
 \xrightarrow{m_B} B.
\]
Each map in the composite is $K$-colinear. This construction uses the $K$-coaction on $C$.
On $\Hom_k(C,R)$, left convolution with $s|_C$ is inverse to left convolution with the inclusion of $C$ in $R$, by the two antipode identities. Thus $\Theta$ is injective, and $1\otimes\Theta$ is an injective $K$-colinear right $B$-linear endomorphism of $M=W\otimes V\otimes B$. Under the transport of Lemma~\ref{lem:3.1}(3), $M$ is a finitely generated free left $T$-module, hence of finite uniform dimension by the hypothesis on the left regular module of $R$. Thus $\im(1\otimes\Theta)$ is essential in $M$.

Introducing $W=V^\vee$ allows us to use the coevaluation $k\to W\otimes V$. Tensoring it with $B$ gives the nonzero $K$-colinear right $B$-linear map $B\to M$ sending $b$ to $\sum_i w_i\otimes v_i\otimes b$, which becomes left $T$-linear after transport. Since $\im(1\otimes\Theta)$ is essential in $M$, it contains the image of some $0\ne b\in B$ under this map. Comparing coefficients in the basis $\{w_i\}$ gives $v_i\otimes b\in\im\Theta$ for every $i$ with the same $b$, and hence $\varepsilon_C\otimes b\in\im\Theta$. Choose $g\in\Hom_k(C,B)$ with $\Theta(g)=\varepsilon_C\otimes b$. In $\Hom_k(C,R)$ the inverse convolution gives
\[
g(x)=\sum x_1\Theta(g)(x_2)=\sum x_1\varepsilon_C(x_2)b=xb.
\]
Thus $I_C=\{b\in B : Cb\subseteq B\}$ is a nonzero right ideal of $B$. Here $R/B$ denotes the quotient by the $K$-subcomodule $B$ in the category of left $K$-comodules, not a quotient algebra. If
$p\colon C\otimes B\to R/B$ sends $x\otimes b$ to $xb+B$, then $I_C$ is the kernel of
$(1_V\otimes p)(\coev_C\otimes 1_B)\colon B\to V\otimes(R/B)$, where $\coev_C$ is the coevaluation for the right dual of $C$. The map $p$ is colinear because $B$ is a $K$-subcomodule and multiplication in $R$ is colinear. Thus $I_C$ is a $K$-subcomodule.

For $b\in I_C$ and $x\in C$, multiplicativity of $\Delta_R$ gives the first equality below. The second follows from $\sum s(x_1)x_2\otimes x_3=1\otimes x$.
\begin{equation}\label{eq:3.5}
\begin{aligned}
\sum (s(x_1)\otimes 1)\Delta_R(x_2 b)
&=\sum s(x_1)x_2(x_{3,-1}\cdot b_1)\otimes x_{3,0}b_2\\
&=\sum (x_{-1}\cdot b_1)\otimes x_0 b_2 \in B\otimes B.
\end{aligned}
\end{equation}
Define $F\colon C\to B\otimes(R/B)$ by $F(x)=\sum b_1\otimes(x b_2+B)$. Projecting \eqref{eq:3.5} to $B\otimes(R/B)$ yields $\sum x_{-1}\cdot_1 F(x_0)=0$, where $K$ acts on the first tensor factor. The linear map $F\mapsto [x\mapsto \sum x_{-1}\cdot_1 F(x_0)]$ is invertible, with inverse $F\mapsto[x\mapsto\sum S_K(x_{-1})\cdot_1 F(x_0)]$ by coassociativity and the antipode identities. Thus $F=0$. Writing $\Delta_R(b)=\sum_j p_j\otimes q_j$ with the $p_j$ linearly independent in $B$ now gives $xq_j\in B$ for every $x\in C$. Hence $\Delta_R(I_C)\subseteq B\otimes I_C$. The restriction of the counit to $I_C$ is nonzero by the right counit identity, since $I_C\ne 0$. Pick $a\in I_C$ with $\varepsilon_R(a)=1$.

Choose a finite-dimensional subcoalgebra $C'\subset B$ that contains $a$ and is a $K$-subcomodule. The operator $g\mapsto (s|_{C'})*g$ on
$\Hom_k(C',B_2)$ is a right $B_2$-linear injection with inverse on the ambient $\Hom_k(C',B)$ given by left convolution with the inclusion of $C'$. Its image is essential because $(B_2)_{B_2}$ has finite uniform dimension. Intersect that image with the nonzero right submodule $\varepsilon_{C'}\otimes B_2$. For an element $\varepsilon_{C'}\otimes b_0$ in the intersection with $b_0\ne 0$, inverse convolution gives the map $x\mapsto xb_0$ with values in $B_2$. Thus $I'_{C'}=\{b'\in B_2 : C'b'\subseteq B_2\}$ is nonzero. The kernel description and \eqref{eq:3.5}, applied to $C'\subset B$ and $B_2\subset B$, show that $I'_{C'}$ is a $K$-subcomodule and $\Delta_R(I'_{C'})\subseteq B_2\otimes I'_{C'}$. Choose $b'\in I'_{C'}$ with $\varepsilon_R(b')=1$.

Then $y=ab'\in I_C\cap B_2$ and $\varepsilon_R(y)=1$. In the braided product formula
\[
\Delta_R(ab')=\sum a_1(a_{2,-1}\cdot b'_1)\otimes a_{2,0}b'_2
\]
the second factor belongs to $I_C$ because $I_C$ is a $K$-subcomodule and a right ideal of $B$. Both factors can be taken in $B_2$ because $y\in B_2$, a subcoalgebra. Thus $\Delta_R(y)\in B_2\otimes(I_C\cap B_2)$. On this tensor product the inverse braiding sends $p\otimes q$ to $\sum q_0\otimes S_K^{-1}(q_{-1})\cdot p$ in $(I_C\cap B_2)\otimes B_2$, using the coaction on $I_C\cap B_2$ and the action on $B_2$.

Write $y=s(z)$ with $z\in B$. Here $s^{-1}\colon B\to R$ denotes the inverse of the bijection $s\colon R\to B$, and its restriction to $B_2$ has image $B$. The braided anti-comultiplicative identity gives
\[
1=\varepsilon_R(z)1=m_R(s\otimes 1)\Delta_R(z)
 =m_R(1\otimes s^{-1})c_{R,R}^{-1}\Delta_R(y).
\]
The last expression lies in $I_C$ by the right ideal property. Hence $1\in I_C$ and $C\subseteq B$. Every element of $R$ lies in such a subcoalgebra $C$, so $B=R$.
\end{proof}

\subsection{Invertibility of the prebraiding and duals of finite-dimensional objects}

Over a base Hopf algebra with arbitrary antipode, local finiteness of the $K$-action makes the prebraiding invertible (Lemma~\ref{lem:3.2}) and gives both duals of each finite-dimensional object (Lemma~\ref{lem:3.3}).

\begin{lemma}\label{lem:3.2}
Let $K$ be an arbitrary ordinary Hopf algebra, $X\in\YD{K}$ an object with locally finite $K$-action, and $C$ any left $K$-comodule. Then the prebraiding map $\gamma_{C,X}\colon C\otimes X\to X\otimes C$, $c\otimes x\mapsto \sum (c_{-1}\cdot x)\otimes c_0$, is bijective.
\end{lemma}

\begin{proof}
Suppose first that $S_K$ is injective. Let $Z=K\otimes C$ be the free Yetter--Drinfeld module on the left $K$-comodule $C$. It has left $K$-action by left multiplication on $K$ and coaction $\rho_Z(a\otimes c)=\sum a_1 c_{-1}S_K(a_3)\otimes (a_2\otimes c_0)$. The map $c\mapsto 1\otimes c$ is a colinear embedding. For a colinear map $f$ from $C$ to a Yetter--Drinfeld module, the extension is $a\otimes c\mapsto a\cdot f(c)$.

For any $Y\in\YD{K}$, the tensor algebra $T_k(Y)$ with $Y$ primitive is a connected graded braided Hopf algebra for the canonical prebraiding of $\YD{K}$, with antipode given by Takeuchi's formula, the convolution geometric series for the inverse of $\mathrm{id}_{T_k(Y)}$ in powers of $\mathrm{id}_{T_k(Y)}-\eta\varepsilon$, where $\eta$ and $\varepsilon$ denote the unit and counit of $T_k(Y)$. Moreover, $T_k(Y)$ is weakly finite: if $AB=I_m$ in $M_m(T_k(Y))$, then the degree~$0$ part $A_0$ is invertible, so $A$ is invertible in the completion $M_m(\widehat{T_k(Y)})$ with respect to degree, forcing $BA=I_m$ already in $M_m(T_k(Y))$. By Proposition~\ref{prop:2.6}(2), $S_{T_k(Y)}$ is injective. In degree~$2$, the braided anti-multiplicative identity gives $S_{T_k(Y)}|_{Y^{\otimes 2}}=c_{Y,Y}$, so $c_{Y,Y}$ is injective. Taking $Y=Z\oplus X$ and restricting $c_{Y,Y}$ to $(1\otimes C)\otimes X$ shows $\gamma_{C,X}$ is injective.

Any finite subset of $X$ lies in a finite-dimensional $K$-subcomodule $U$. Its $K$-span $X_0=K\cdot U$ is finite-dimensional by local finiteness and is a subcomodule by \eqref{eq:yd-compat}. Thus $X_0$ is a finite-dimensional $\YD{K}$-subobject of $X$. For any finite-dimensional subcomodule $C_0\subseteq C$, the restriction $\gamma_{C_0,X_0}\colon C_0\otimes X_0\to X_0\otimes C_0$ is an injection between spaces of equal finite dimension, hence bijective. Taking the union over all $C_0,X_0$ gives bijectivity of $\gamma_{C,X}$.

For an arbitrary base Hopf algebra $K$, pass to the residually finite-dimensional quotient $\bar K=K/J$ of Lemma~\ref{lem:2.5}. Then $S_{\bar K}$ is injective, $J\cdot X=0$, and $\gamma_{C,X}$ is unchanged as a linear map upon descending $X$ and $C$ to $\bar K$; hence it is bijective.
\end{proof}

By Lemma~\ref{lem:3.2}, the full monoidal subcategory $\mathcal{C}_{\mathrm{lf}}\subseteq\YD{K}$ of objects with locally finite $K$-action is braided. The following lemma gives left and right duals for its finite-dimensional objects.

\begin{lemma}\label{lem:3.3}
Every finite-dimensional object $X\in\mathcal{C}_{\mathrm{lf}}$ admits both a right dual and a left dual in $\mathcal{C}_{\mathrm{lf}}$.
\end{lemma}

\begin{proof}
Write $\pi(h)x=h\cdot x$. By Lemma~\ref{lem:3.2} with $C=K$, $\gamma_{K,X}(h\otimes x)=\sum \pi(h_1)x\otimes h_2$ is bijective and right $K$-colinear with respect to the right regular coaction on the $K$-factor in both tensor products, so its inverse has the unique form $\gamma_{K,X}^{-1}(x\otimes h)=\sum h_2\otimes \bar\pi(h_1)x$, where $\bar\pi$ is the convolution inverse of $\pi$ on $K^{\cop}$, so $\bar\pi$ is anti-multiplicative. For every left $K$-comodule $C$, $\gamma_{C,X}^{-1}(x\otimes c)=\sum c_0\otimes \bar\pi(c_{-1})x$. Choose a basis $\{x_j\}$ of $X$ and write $\rho_X(x_j)=\sum_i a_{ji}\otimes x_i$. Let $V$ have underlying vector space $X^*$ with dual basis $\{f_i\}$. Equip $V$ with the left $K$-action $(h\cdot f)(x)=f(\bar\pi(h)x)$ and the coaction $\rho_V(f_i)=\sum_j S_K(a_{ji})\otimes f_j$, which is defined for arbitrary $S_K$. Then $\ev\colon X\otimes V\to k$ and $\coev\colon k\to V\otimes X$ are $K$-colinear and $K$-linear. For any left $K$-comodule $C$, the $K$-colinear composite
\[
C\otimes V \xrightarrow{\coev\otimes 1\otimes 1} V\otimes X\otimes C\otimes V
\xrightarrow{1\otimes\gamma_{C,X}^{-1}\otimes 1} V\otimes C\otimes X\otimes V
\xrightarrow{1\otimes 1\otimes\ev} V\otimes C
\]
sends $c\otimes f\mapsto\sum (c_{-1}\cdot f)\otimes c_0$. Taking $C=K$ and applying $\varepsilon_K$ to the right factor verifies \eqref{eq:yd-compat} for $V$, so $V=X^\vee$ is a right dual of $X$ in $\mathcal{C}_{\mathrm{lf}}$. Composing $\ev$ with $c_{V,X}$ and $\coev$ with $c_{X,V}^{-1}$ yields a left dual $(V,\ev_L,\coev_L)$ of $X$ in $\mathcal{C}_{\mathrm{lf}}$.
\end{proof}

\begin{proof}[Proof of Theorem~\ref{thm:1.1}(2)]
Work in $\mathcal{C}_{\mathrm{lf}}$. Finite uniform dimension of the regular modules makes $R$ weakly finite, and Lemma~\ref{lem:3.2} makes $c_{R,R}$ invertible. Proposition~\ref{prop:2.6}(1) therefore gives injectivity of $s=S_R$. Set $B=s(R)$ and $B_2=s^2(R)$. Both are subalgebras and subcoalgebras in $\mathcal{C}_{\mathrm{lf}}$ by the braided antipode identities and the $K$-linearity and $K$-colinearity of $s$. Write $s_0\colon R\to B$ and $s_1\colon B\to B_2$ for its two restrictions with these codomains.

For a braided algebra anti-isomorphism $\sigma\colon P\to Q$, a left $Q$-module object $M$ with action $\mu_Q$ acquires a right $P$-action $\mu_Q(\sigma\otimes 1)c_{M,P}$. A right $Q$-module object acquires a left $P$-action $\mu_Q(1\otimes\sigma)c_{P,M}$. Naturality, the hexagon identities and $\sigma m_P=m_Q(\sigma\otimes\sigma)c_{P,P}$ give associativity of the transported actions. The maps
\begin{align*}
F_{\sigma,V}&=(\sigma\otimes 1)c_{V,P}\colon V\otimes P\to Q\otimes V,\\
G_{\sigma,V}&=(1\otimes\sigma)c_{P,V}\colon P\otimes V\to V\otimes Q
\end{align*}
send $v\otimes p$ to $(1_Q\otimes v)\cdot p$ and $p\otimes v$ to $p\cdot(v\otimes 1_Q)$, respectively, for the transported actions on the targets. They are invertible because the braidings and $\sigma$ are invertible. Thus they identify the transported modules with free right and free left $P$-modules, respectively.

Let $C\subset R$ be a nonzero finite-dimensional subcoalgebra in $\YD{K}$, as in Lemma~\ref{lem:2.4}, and let $(V,\ev_L,\coev_L)$, with $V={}^\vee C$, be its left dual from Lemma~\ref{lem:3.3}. Define the left $B$-linear endomorphism $\Phi$ of $B\otimes V$ in $\YD{K}$ by
\begin{align*}
B\otimes V &\xrightarrow{1\otimes 1\otimes\coev_L} B\otimes V\otimes C\otimes V
\xrightarrow{1\otimes 1\otimes\Delta_C\otimes 1} B\otimes V\otimes C\otimes C\otimes V\\
&\xrightarrow{1\otimes\ev_L\otimes s_0\otimes 1}
B\otimes B\otimes V
\xrightarrow{m_B\otimes 1} B\otimes V,
\end{align*}
where $s_0$ in this composite is restricted to $C$. Replacing $B$ by $R$ and $s_0|_C$ by the inclusion $i_C\colon C\hookrightarrow R$ defines an endomorphism $\Psi$ of $R\otimes V$. Let $\iota\colon B\hookrightarrow R$ and $j=\iota\otimes\mathrm{id}_V$. Identify $R\otimes V$ with $\Hom_k(C,R)$ by $r\otimes v\mapsto[x\mapsto r\ev_L(v\otimes x)]$. In this identification, $j\Phi$ is right convolution with $s|_C$ after $j$, and $\Psi$ is right convolution with $i_C$. For $f\in\Hom_k(C,B)$, coassociativity and the antipode identity give
\[
  (\Psi j\Phi)(f)(x)
   =\sum \iota(f(x_1))s(x_2)x_3
   =\sum \iota(f(x_1))\varepsilon_C(x_2)
   =\iota(f(x)).
\]
Here $f$ is identified with its tensor in $B\otimes V$. Thus $\Psi\circ j\circ\Phi=j$, and $\Phi$ is injective.

The image $E'$ of $F_{s_0,V}^{-1}\Phi F_{s_0,V}$ is essential in the finitely generated free right $R$-module $V\otimes R$, by finite uniform dimension of $R_R$. For a basis $\{v_i\}$ of $V$, pull back $E'\cap(v_i\otimes R)$ along $r\mapsto v_i\otimes r$ to obtain essential right ideals of $R$. Their finite intersection
\[
I=\{r\in R:V\otimes r\subseteq E'\}
\]
is essential and nonzero. The transported endomorphism is a $\YD{K}$-morphism, hence $E'$ is a $\YD{K}$-subobject. If $q\colon V\otimes R\to (V\otimes R)/E'$ is the quotient and $V^\vee$ is the right dual of $V$ with coevaluation $\coev_V$, then $I$ is the kernel of
$(1\otimes q)(\coev_V\otimes 1)$. Thus $I$ too is a $\YD{K}$-subobject. Naturality and invertibility give $c_{V,R}(V\otimes I)=I\otimes V$. Consequently $F_{s_0,V}(V\otimes I)=s(I)\otimes V\subseteq\im\Phi$. For $0\ne a\in s(I)$, choose $v\in V$ with $\ev_L(v\otimes -)=\varepsilon_C$. Then $a\otimes v\in\im\Phi$ and $\Psi(a\otimes v)$ is the map $x\mapsto ax$ with values in $B$. This proves that
$L_C=\{b\in B:bC\subseteq B\}$ is a nonzero left ideal. Here $R/B$ is the quotient object in $\mathcal{C}_{\mathrm{lf}}$. The ideal $L_C$ is a $\YD{K}$-subobject because it is the kernel of the composite
\[
B\xrightarrow{1\otimes\coev_L} B\otimes C\otimes V
 \xrightarrow{p\otimes 1} (R/B)\otimes V,\qquad
p(b\otimes x)=bx+B.
\]

For $b\in L_C$ and $x\in C$, multiplicativity of $\Delta_R$ and the right antipode identity give
\begin{align*}
\sum \Delta_R(bx_1)(1\otimes s(x_2))
 &=\sum b_1(b_{2,-1}\cdot x_1)\otimes b_{2,0}x_2s(x_3)\\
 &=\sum b_1(b_{2,-1}\cdot x)\otimes b_{2,0}.
\end{align*}
The first expression lies in $B\otimes B$. Put $P\colon B\to\Hom_k(C,R/B)$, $P(b)(x)=bx+B$, and identify $\Hom_k(C,R/B)\otimes B$ with $\Hom_k(C,(R/B)\otimes B)$. On this space define
\begin{align*}
\bigl(\Lambda(\phi\otimes b)\bigr)(x)
  &=\sum\phi(b_{-1}\cdot x)\otimes b_0,\\
\bigl(\Lambda^{-1}(\phi\otimes b)\bigr)(x)
  &=\sum\phi(S_K(b_{-1})\cdot x)\otimes b_0.
\end{align*}
Coassociativity gives
\begin{align*}
\bigl(\Lambda\Lambda^{-1}(\phi\otimes b)\bigr)(x)
 &=\sum\phi\bigl((S_K(b_{-1,1})b_{-1,2})\cdot x\bigr)\otimes b_0
 =\phi(x)\otimes b,\\
\bigl(\Lambda^{-1}\Lambda(\phi\otimes b)\bigr)(x)
 &=\sum\phi\bigl((b_{-1,1}S_K(b_{-1,2}))\cdot x\bigr)\otimes b_0
 =\phi(x)\otimes b.
\end{align*}
Projecting the coproduct calculation modulo $B$ in its first factor yields
\[
\bigl(\Lambda((P\otimes 1)\Delta_R(b))\bigr)(x)
  =\sum\bigl(b_1(b_{2,-1}\cdot x)+B\bigr)\otimes b_{2,0}=0.
\]
Thus $(P\otimes 1)\Delta_R(b)=0$ and $\Delta_R(b)\in\ker P\otimes B=L_C\otimes B$. Since $L_C\ne 0$, the left counit identity yields an $a\in L_C$ with $\varepsilon_R(a)=1$.

Choose a finite-dimensional subcoalgebra $C'\subset B$ in $\YD{K}$ containing $a$ and let $V'$ be its left dual. Form $\Phi'$ on $B_2\otimes V'$ as above with the antipode map $s_1|_{C'}$ and ambient algebra $B$. Use the composite of the two free-module identifications
\begin{equation}\label{eq:double-transport}
\begin{split}
D\colon R\otimes V' &\xrightarrow{G_{s_0,V'}} V'\otimes B
 \xrightarrow{F_{s_1,V'}} B_2\otimes V',\\
D&=(s_1\otimes 1)c_{V',B}(1\otimes s_0)c_{R,V'}
  =(s^2\otimes 1)c_{V',R}c_{R,V'}.
\end{split}
\end{equation}
First the left $B_2$-action is transported to a right $B$-action and then to a left $R$-action. The resulting endomorphism $D^{-1}\Phi'D$ has essential image $E''$ in the finitely generated free left $R$-module $R\otimes V'$, by finite uniform dimension of the left regular module of $R$. Intersect $E''$ with $R\otimes v'$ for each basis vector $v'$ of $V'$. The resulting essential left ideals intersect in the nonzero left ideal $I'=\{r\in R:r\otimes V'\subseteq E''\}$. Let $W'$ be the left dual of $V'$, with coevaluation $\coev_{V',L}\colon k\to V'\otimes W'$, and let $q''\colon R\otimes V'\to(R\otimes V')/E''$. Then $I'$ is the kernel of the $\YD{K}$-morphism $(q''\otimes 1)(1\otimes\coev_{V',L})$, as is seen by expanding the coevaluation in a dual basis. The restricted braidings in \eqref{eq:double-transport} send $I'\otimes V'$ onto $V'\otimes I'$ and then back onto $I'\otimes V'$. Therefore $D(I'\otimes V')=s^2(I')\otimes V'\subseteq\im\Phi'$.
Take $0\ne b_0'\in s^2(I')$ and let $v'\in V'$ represent $\varepsilon_{C'}$. Right convolution with $i_{C'}\colon C'\hookrightarrow B$ sends $b_0'\otimes v'\in\im\Phi'$ to the map $x\mapsto b_0'x$ with values in $B_2$. Hence $L'_{C'}=\{b'\in B_2:b'C'\subseteq B_2\}$ is nonzero.

Apply the coideal calculation to $C'\subset B$ and $B_2\subset B$ to get $\Delta_R(L'_{C'})\subseteq L'_{C'}\otimes B_2$ and choose $b\in L'_{C'}$ with $\varepsilon_R(b)=1$. Then $u=ba\in L_C\cap B_2$ and $\varepsilon_R(u)=1$. In the formula
\[
\Delta_R(ba)=\sum b_1(b_{2,-1}\cdot a_1)\otimes b_{2,0}a_2,
\]
the first factor lies in $L_C$ by stability under the action and the left ideal property. Since $u\in B_2$, this gives $\Delta_R(u)\in(L_C\cap B_2)\otimes B_2$. The inverse braiding restricts to $c_{B_2,L_C\cap B_2}^{-1}$ on this tensor product, with image in $B_2\otimes(L_C\cap B_2)$. Write $u=s(z)$ with $z\in B$ and let $s^{-1}\colon B\to R$ be the inverse of $s_0$. The braided anti-comultiplicative and antipode identities give
\[
1=\varepsilon_R(z)1=m_R(s^{-1}\otimes 1)c_{R,R}^{-1}\Delta_R(u).
\]
This is in $L_C$ because $s^{-1}(B_2)=B$. Hence $1\in L_C$ and $C\subseteq B$. Every element of $R$ lies in such a subcoalgebra $C$, proving surjectivity.
\end{proof}

\section{Homological applications to bosonizations and smash products}\label{sec:homological}

We study when the Gorenstein properties descend from the bosonization $A=R\# K$ to $R$. For finite-dimensional bases we also prove descent of the GK-Cohen--Macaulay property. The degree shift in the $\Ext$ groups depends on the base Hopf algebra $K$.

For clarity we first collect the external theorems on ordinary PI Hopf algebras, Auslander--Gorenstein duality, the tensor product formula for $\Ext$ over Hopf algebras and ascent of the Auslander--Gorenstein property used in this section.

\Needspace{6\baselineskip}
\begin{theorem}\label{thm:homological-tools}
\leavevmode
\interlinepenalty=10000
\begin{enumerate}
\item[\textup{(1)}] \textup{(\cite[Corollaries~0.3 and~3.3]{HTWZ26}, \cite[Theorem~6.1]{Sc26}, \cite[Theorems~0.1--0.2]{WZ03})} Every noetherian PI ordinary Hopf $k$-algebra $H$ has bijective antipode and is Auslander--Gorenstein, GK-Cohen--Macaulay and AS-Gorenstein in the sense of Wu and Zhang, with $\injdim_H H=\injdim_{H^{\op}} H=\GKdim_k H<\infty$.
\item[\textup{(2)}] \textup{(\cite[Lemma~2.3(4), Proposition~3.2 and Lemma~3.3]{WZ03})} Let $R$ be a noetherian PI algebra. If $\injdim_R R=b<\infty$, there exists a simple left $R$-module $S$ with $\Ext_R^b(S,R)\ne 0$. If $R$ has finite injective dimension on both sides and a finitely generated left $R$-module $M$ satisfies $\Ext_R^i(M,R)=0$ for $i\ne e$, then $M\cong\Ext_{R^{\op}}^e(\Ext_R^e(M,R),R)$, and both assertions hold symmetrically on the right. If, for some $e\ge 0$, every simple left or right $R$-module $S$ satisfies $\Ext^i(S,R)=0$ for $i\ne e$ and $\Ext^e(S,R)\ne 0$, and $\Ext^e(-,R)$ is exact on modules of finite length on both sides, then $R$ is AS-Gorenstein in the sense of Wu and Zhang, of dimension~$e$.
\item[\textup{(3)}] \textup{(\cite[Lemma~1.11]{BG97}, \cite[Lemma~3.4]{WZ03})} Let $H$ be an ordinary Hopf $k$-algebra with bijective antipode and let $V$ be a finite-dimensional left $H$-module. With the diagonal left $H$-action $h\cdot(v\otimes a)=\sum(h_1\cdot v)\otimes h_2a$ on $V\otimes H$, the fundamental theorem of Hopf modules gives an isomorphism of left $H$-modules $V\otimes H\xrightarrow{\sim} H^{\oplus\dim_k V}$, yielding $k$-vector space isomorphisms $\Ext_H^i(V,H)\cong V^*\otimes \Ext_H^i(k,H)$ for all $i\ge 0$, and symmetrically on the right.
\item[\textup{(4)}] \textup{(\cite[Theorem~4.2]{Ek89}, \cite[Proposition~2.1]{ASZ99}, \cite[Sections~2.3 and~3.2]{Lev92})} If $B$ is a noetherian Auslander--Gorenstein ring and $\sigma$ is an automorphism of $B$, then both $B[u;\sigma]$ and $B[u^{\pm 1};\sigma]$ are Auslander--Gorenstein. If $A$ is a positively filtered ring whose associated graded ring $\gr A$ is noetherian and Auslander--Gorenstein and whose Rees ring is noetherian on both sides, then $A$ is Auslander--Gorenstein.
\end{enumerate}
\end{theorem}

In part~\textup{(2)}, biduality follows from the double $\Ext$ spectral sequence, and the final criterion is \cite[Proposition~3.2]{WZ03} applied to the single-degree case of \cite[Hypothesis~2.1]{WZ03}. In particular, when both self-injective dimensions equal $e$ and $\Ext^i(S,R)=0$ for all $i\ne e$ and every simple module $S$ on either side, biduality gives $\Ext^e(S,R)\ne 0$ and the long exact sequence gives exactness of $\Ext^e(-,R)$ on modules of finite length. The filtered assertion in part~\textup{(4)} follows from the comparison in \cite[Section~3.2]{Lev92}. In the positive filtration, good filtrations are separated and are induced on submodules. For a finitely generated left $A$-module $M$, the associated graded of $\Ext_A^i(M,A)$ is a subquotient of $\Ext_{\gr A}^i(\gr M,\gr A)$. On each side this gives the injective dimension bound by vanishing above the corresponding self-injective dimension of $\gr A$. If $N\subseteq\Ext_A^i(M,A)$, then $\gr N$ has grade at least $i$ over $\gr A$ by the Auslander condition and exactness of grade over an Auslander--Gorenstein ring. The comparison of grades gives $j_{A^{\op}}(N)\ge i$. The right-module case follows similarly.

\subsection{Descent of the Auslander--Gorenstein property and finite-dimensional bases}

Whenever $S_K$ is bijective, a smash product $A=R\# K$ is free as a left and right $R$-module, and the inclusion $R\hookrightarrow A$ splits on both sides. For a bosonization with bijective antipode, $R$ is a right coideal subalgebra of $A^{\cop}$ and $A^{\cop}$ is faithfully flat over $R$ on both sides. Descent follows from Liu and Wu's theorem \cite[Proposition~2.3]{LW12}. The same induction argument works for an arbitrary smash product with bijective $S_K$.

\begin{proposition}\label{prop:gorenstein-descent}
Let $K$ be an ordinary Hopf algebra with bijective antipode $S_K$, let $R$ be a left $K$-module algebra, and set $A=R\# K$. If $R$ and $A$ are noetherian and $A$ is Auslander--Gorenstein, then $R$ is Auslander--Gorenstein with $\injdim_R R\le\injdim_A A$ and $\injdim_{R^{\op}} R\le\injdim_{A^{\op}} A$.
\end{proposition}

\begin{proof}
Since $S_K$ is bijective, $A$ is free on both sides over $R$, and $R\hookrightarrow A$ splits separately as a left and as a right $R$-module map. Restriction of an injective left $A$-module is left $R$-injective by exactness of $A_R\otimes_R -$, so $\injdim_R R\le\injdim_R A\le\injdim_A A$, and symmetrically on the right.

For any finitely generated left $R$-module $M$, exactness of induction $A\otimes_R -$, the $\Hom$ adjunction and a resolution of $M$ by finitely generated projective $R$-modules give right $A$-module isomorphisms
\begin{equation}\label{eq:induction-ext}
\Ext_A^i(A\otimes_R M,A)\cong\Ext_R^i(M,{}_R A)\cong\Ext_R^i(M,R)\otimes_R A.
\end{equation}
If $N\subseteq\Ext_R^i(M,R)$ is a right $R$-submodule, then $N$ is finitely generated and $N\otimes_R A\subseteq\Ext_A^i(A\otimes_R M,A)$. The Auslander condition for $A$ gives $\Ext_{A^{\op}}^j(N\otimes_R A,A)=0$ for $j<i$. By the corresponding induction adjunction for right modules, this group is $\Ext_{R^{\op}}^j(N,A_R)$, which contains $\Ext_{R^{\op}}^j(N,R)$ as a direct summand. Thus $\Ext_{R^{\op}}^j(N,R)=0$ for $j<i$. The right-module case follows similarly.
\end{proof}

When $\dim_k K<\infty$, induction $W\mapsto A\otimes_R W$ preserves finite-dimensional modules and GK dimension. We use this to descend the two AS-Gorenstein conditions and the GK-Cohen--Macaulay property.

\begin{proof}[Proof of Theorem~\ref{thm:gorenstein-bosonizations}(1)]
Put $n=\dim_k K$ and $A=R\# K$. Then $S_K$ is bijective and $A$ is free of rank $n$ on both sides over $R$, so $A$ is noetherian. The left regular representation embeds $A\hookrightarrow \End_R(A_R)\cong M_n(R)$. Since $R$ is noetherian PI, its prime radical $N_R$ is nilpotent and $R/N_R$ embeds in a finite product of simple Artinian rings finite over their centers, so $M_n(R/N_R)$ satisfies a standard polynomial identity in any characteristic. A product of sufficiently many copies of this identity in disjoint sets of variables vanishes on $M_n(R)$ because $M_n(N_R)$ is nilpotent. It follows that $M_n(R)$ and $A$ are PI.

By \cite[Corollary~0.3]{HTWZ26}, $A$ is finitely generated as a $k$-algebra. By Theorem~\ref{thm:homological-tools}(1), it is AS-Gorenstein in the sense of Wu and Zhang, AG and GK-Cohen--Macaulay with injective dimensions $d=\GKdim_k A$. The $K$-submodules generated by the $R$-coefficients of a finite set of algebra generators of $A$ are finite-dimensional and generate $R$ as an algebra. Every simple module of a finitely generated PI $k$-algebra is finite-dimensional over $k$. By Kaplansky's theorem, the corresponding primitive quotient is simple Artinian and finite over its center. By the Artin--Tate lemma, this center is finitely generated as a $k$-algebra. It is therefore finite over $k$ by Zariski's lemma. Put $E_\ell=\Ext_A^d({}_A k,A)$ and $E_r=\Ext_{A^{\op}}^d(k_A,A)$. Applying biduality (Theorem~\ref{thm:homological-tools}(2)) to ${}_A k$ and the tensor product formula for $\Ext$ over Hopf algebras (Theorem~\ref{thm:homological-tools}(3)) to $E_\ell$ gives
\[
1=\dim_k k = \dim_k \Ext_{A^{\op}}^d(E_\ell,A) = (\dim_k E_\ell)(\dim_k E_r),
\]
so $\dim_k E_\ell=\dim_k E_r=1$ and $A$ is AS-Gorenstein with respect to the augmentation as well.

By Proposition~\ref{prop:gorenstein-descent}, $R$ is AG with $\injdim_R R,\injdim_{R^{\op}} R\le d$. For any finite-dimensional left $R$-module $W$, the induced module $V=A\otimes_R W$ has $k$-dimension $n\dim_k W$. By Theorem~\ref{thm:homological-tools}(3) on $A$, $\Ext_A^i(V,A)=0$ for $i\ne d$ and $\dim_k\Ext_A^d(V,A)=n\dim_k W$. On the other hand, \eqref{eq:induction-ext} gives $\Ext_A^i(V,A)\cong\Ext_R^i(W,R)^{\oplus n}$ as vector spaces, so $\Ext_R^i(W,R)=0$ for $i\ne d$ and $\dim_k\Ext_R^d(W,R)=\dim_k W$. Taking $W={}_R k$ gives $\injdim_R R=d$ and $\dim_k\Ext_R^d(k,R)=1$; the right-module case follows similarly. Since every simple $R$-module is finite-dimensional, Theorem~\ref{thm:homological-tools}(2) shows that $R$ is AS-Gorenstein in the sense of Wu and Zhang as well.

Finally, pick a finite-dimensional $K$-stable generating subspace $U\subset R$ containing $1$; then $U\# K$ generates $A$. For any finitely generated left $R$-module $M$ with finite-dimensional generating subspace $M_0$, the identification $A\otimes_R M\cong K\otimes M$ from the right $R$-module decomposition of $A$ yields $1\otimes U^m M_0\subseteq (U\# K)^m(1\otimes M_0)$ and $(U\# K)^{2m}(K\otimes M_0)\subseteq K\otimes U^{2m}M_0$, so $\GKdim_k(A\otimes_R M)=\GKdim_k M$. Taking $M=R$ gives $\GKdim_k A=\GKdim_k R=d$, proving \eqref{eq:1.1}. Since \eqref{eq:induction-ext} and faithful flatness give $j_R(M)=j_A(A\otimes_R M)$, the GK-Cohen--Macaulay property descends to $R$ on both sides.
\end{proof}

\begin{remark}\label{rem:nonsemisimple-base}
Theorem~\ref{thm:gorenstein-bosonizations}(1) applies directly to nonsemisimple base Hopf algebras. Over a field $k$ of characteristic $p>0$ with a primitive $\ell$-th root of unity $q$ ($\ell>1$, $p\nmid\ell$), write $C_m$ for the cyclic group of order $m$ and fix a generator $g$ of $C_\ell$. Take the nonsemisimple group algebra $K=k[C_\ell\times C_p]$ and $R=(k[x]/(x^\ell))\otimes k[t]$, where $x$ is braided primitive of degree $g$ with $g\cdot x=qx$ and trivial $C_p$-action, and $t$ is primitive with trivial $K$-action and $K$-coaction. The braiding is nontrivial since $q\ne 1$. The algebra $R$ is noetherian and PI. By Theorem~\ref{thm:gorenstein-bosonizations}(1), it satisfies both AS-Gorenstein conditions and is Auslander--Gorenstein and GK-Cohen--Macaulay. Its two injective dimensions and its GK dimension are all~$1$.
\end{remark}

\subsection{Descent from noetherian PI bosonizations}

For an infinite-dimensional base, we compare the Ext groups of finite-dimensional $A$-modules by Le Meur's smash product spectral sequence \cite[Sections~9.2.1--9.2.2]{LM19}.

\begin{proof}[Proof of Theorem~\ref{thm:gorenstein-bosonizations}(2)]
The Hopf projection $A\to K$, $r\#h\mapsto\varepsilon_R(r)h$, makes $K$ a noetherian PI algebra, and $R$ is PI as a subalgebra of $A$. By Theorem~\ref{thm:homological-tools}(1), $S_K$ is bijective. In the left $R$-decomposition $A=R\otimes K$, the extension of a right ideal $I$ of $R$ is $IA=I\otimes K$ and $IA\cap R=I$. In the right $R$-decomposition $A\cong K\otimes R$, the extension of a left ideal $J$ is $AJ\cong K\otimes J$ and $AJ\cap R=J$. Thus noetherianity of $A$ implies that $R$ is left and right noetherian.

By \cite[Corollary~0.3]{HTWZ26}, $A$ is finitely generated as a $k$-algebra, and so is its quotient $K$. Both are Auslander--Gorenstein and AS-Gorenstein in the sense of Wu and Zhang, with injective dimensions $d=\GKdim_k A$ and $c=\GKdim_k K$ by Theorem~\ref{thm:homological-tools}(1). The biduality and tensor product argument of part~(1) for ordinary PI Hopf algebras gives AS-Gorensteinness with respect to their augmentations.

For left $A$-modules $V$ and $M$, Le Meur's spectral sequence \cite[Section~9.2.1]{LM19} is
\begin{equation}\label{eq:smash-spectral-sequence}
E_2^{p,q}=\Ext_K^p\bigl(k,\Ext_R^q(V,M)\bigr) \Longrightarrow \Ext_A^{p+q}(V,M).
\end{equation}
The $K$-action on $\Hom_R(V,M)$ uses bijectivity of $S_K$. For $M=A$, the factorization from \cite[Section~9.2.2]{LM19} gives isomorphisms of $k$-vector spaces
\[
E_2^{p,q}\cong \Ext_R^q(V|_R,R)\otimes\Ext_K^p({}_K k,K).
\]
It requires that $V$ over $R$ and $k$ over $K$ be of type $\mathrm{FP}_{\infty}$, meaning that they admit projective resolutions with finitely generated terms. When $V$ is finite-dimensional these conditions hold by noetherianity of $R$ and $K$. For right modules, apply the same result to $A^{\op}\cong R^{\op}\#K^{\op}$. In this identification $K^{\op}$ has coproduct $\Delta_K$ and antipode $S_K^{-1}$, and the action on $R^{\op}$ is $h\bullet r=S_K^{-1}(h)\cdot r$. The relation $rh=\sum h_2(S_K^{-1}(h_1)\cdot r)$ and the right $R$-module decomposition of $A$ give the opposite smash product isomorphism. The two right-module $\mathrm{FP}_{\infty}$ conditions follow in the same way.

The augmentation condition for $K$ leaves a single column $p=c$ on the second page, with $\Ext_K^c(k,K)$ one-dimensional. All differentials from that page vanish, and in each total degree the abutment has at most one nonzero filtration quotient. Hence for $q\ge 0$ we have the following $k$-linear isomorphisms and vanishing:
\[
\Ext_A^{q+c}(V,A)\cong
\Ext_R^q(V|_R,R)\otimes\Ext_K^c(k,K),
\qquad
\Ext_A^i(V,A)=0\quad(i<c).
\]
Theorem~\ref{thm:homological-tools}(3) and the augmentation condition for $A$ give concentration in degree $d$ for every nonzero finite-dimensional $V$, with dimension $\dim_k V$ in that degree. Taking $V=k$ first gives $d\ge c$. Putting $e=d-c$, we obtain
\begin{equation}\label{eq:ext-concentration}
\Ext_R^q(V|_R,R)=0\quad (q\ne e),\qquad \dim_k\Ext_R^e(V|_R,R)=\dim_k V
\end{equation}
and the corresponding statement for finite-dimensional right $A$-modules. In particular, on both sides the Ext groups of the augmentation module are one-dimensional in degree~$e$ and zero elsewhere.

By Proposition~\ref{prop:gorenstein-descent}, $R$ is Auslander--Gorenstein. We first relate an arbitrary simple left $R$-module $S$ to \eqref{eq:ext-concentration}. The induced module $A\otimes_R S$ is nonzero by faithful flatness and cyclic because $S$ is cyclic. Choose a simple quotient $A$-module $V$ of this cyclic module. The module $V$ is finite-dimensional because $A$ is a finitely generated PI $k$-algebra. By adjunction, the quotient map gives a nonzero $R$-map $S\to V|_R$, which is injective by simplicity.

Put $b=\injdim_R R$. If $b>e$, Wu and Zhang's Lemma~2.3(4) supplies a simple $S$ with $\Ext_R^b(S,R)\ne 0$. For the embedding just constructed, the long exact sequence of $0\to S\to V|_R\to (V|_R)/S\to 0$ contains
\[
\Ext_R^b(V|_R,R)\longrightarrow\Ext_R^b(S,R)
 \longrightarrow\Ext_R^{b+1}((V|_R)/S,R).
\]
The first term vanishes by \eqref{eq:ext-concentration} and the last by the definition of $b$. Thus $b\le e$. Since $\Ext_R^e(k,R)\ne 0$, we have $b=e$. Applying the same argument to $A^{\op}$ gives $\injdim_{R^{\op}}R=e$. This proves \eqref{eq:1.2} and the AS-Gorenstein condition with respect to the augmentation.

For each embedding $S\hookrightarrow V|_R$ as above, let $D_V=\Ext_R^e(V|_R,R)$. It is a finitely generated right $R$-module by noetherianity. Biduality applied to \eqref{eq:ext-concentration} gives
\[
V|_R\cong \Ext_{R^{\op}}^e(D_V,R).
\]
The Auslander condition gives $j_R(S)\ge e$. Since $\injdim_R R=e$, we have $\Ext_R^q(S,R)=0$ for $q\ne e$. Biduality applied to $S$ then gives $\Ext_R^e(S,R)\ne0$. The right-module proof uses the embedding into a finite-dimensional simple right $A$-module obtained from a simple quotient of $S\otimes_R A$, and the Auslander condition on the other side.

Induction along a composition series gives vanishing outside degree~$e$ for modules of finite length, and the long exact sequence gives exactness of the degree-$e$ functor on them. By Theorem~\ref{thm:homological-tools}(2), $\Ext^e(S,R)$ is a simple module on the opposite side for every simple $S$, proving the second AS-Gorenstein condition.
\end{proof}

\begin{example}\label{ex:pi-bosonization}
In characteristic zero, let $D_\infty=\langle t,s\mid s^2=1,\ sts=t^{-1}\rangle$, $R_0=kD_\infty$, and $K_0=k[z^{\pm 1}]$ acting by $z\cdot r=trt^{-1}$ with trivial coaction. The cyclic submodule $K_0\cdot s$ contains the linearly independent elements $t^{2n}s$ for $n\in\mathbb{Z}$. The bosonization is the noetherian PI algebra $R_0\# K_0\cong R_0[w^{\pm 1}]$ with $w=t^{-1}z$ central. Set $K=K_0\otimes kC_2$ and $R=R_0\otimes k[x]/(x^2)$ with the tensor product Yetter--Drinfeld structures. Equip $R_0$ with its usual group-algebra Hopf structure. Let $x$ be braided primitive, of degree equal to the nonidentity element of $C_2$, which acts on it by $-1$. The bosonization $R\# K$ is the tensor product of $R_0\# K_0$ with the four-dimensional bosonization of the braided exterior algebra $k[x]/(x^2)$. As an extension that is free of finite rank on both sides over $R_0\# K_0$, it is noetherian and embeds in $M_4(R_0\# K_0)$, so it is PI. The braiding is nontrivial, and $K\cdot(s\otimes 1)$ is infinite-dimensional by restriction to $K_0\otimes 1$.
\end{example}

\subsection{Smash products over polycyclic-by-finite group algebras and enveloping algebras}

Polycyclic-by-finite group algebras $k\Gamma$ and enveloping algebras $U(\mathfrak{g})$ of finite-dimensional Lie algebras provide two classical families of base Hopf algebras for Theorem~\ref{thm:gorenstein-smash-products}. The theorem applies to arbitrary noetherian coefficient algebras with the specified augmentation-preserving actions, including non-PI algebras.

\begin{proof}[Proof of Theorem~\ref{thm:gorenstein-smash-products}]
\emph{Case 1: $K=k\Gamma$ with $\Gamma$ polycyclic-by-finite of Hirsch length $c=h(\Gamma)$.} Choose a normal polycyclic subgroup $\Gamma_0\lhd\Gamma$ of finite index and a subnormal series $1=\Gamma_m\lhd\cdots\lhd\Gamma_0$ with cyclic factors (so $c$ counts the infinite cyclic factors). Include the finite-index step $\Gamma_0\lhd\Gamma$ and write $B=R\# k\Lambda_0\subseteq T=R\# k\Lambda_1$ at each step of the series.

If $[\Lambda_1:\Lambda_0]<\infty$, the canonical $B$-bimodule projection $\pi\colon T\to B$ onto the $\Lambda_0$-component induces a $(T,B)$-bimodule isomorphism $T\xrightarrow{\sim}\Hom_B({}_B T,{}_B B)$, $y\mapsto [x\mapsto \pi(xy)]$, and symmetrically on the right. For representatives $g_i$ of the cosets $\Lambda_0g_i$, put $u_i=1\#g_i$. The inverse to the displayed map sends $f$ to $\sum_i u_i^{-1}f(u_i)$, as follows from $\pi(u_j u_i^{-1})=\delta_{ji}1$. Coset representatives give finite bases for $T$ as a free module on both sides over $B$, so $T$ is noetherian. Restriction of a projective $T$-resolution and the displayed bimodule isomorphism give $\Ext_T^n(M,T)|_{B^{\op}}\cong\Ext_B^n(M,B)$ for every left $T$-module $M$, and the corresponding isomorphism on the right. The split inclusion $B\hookrightarrow T$ and the Ext isomorphisms give equality of the injective dimensions and preserve $\Ext^\bullet(k,-)$ with regular-module coefficients. The ring $T$ is strongly graded by the finite quotient $\Lambda_1/\Lambda_0$ with identity component $B$, so the Auslander--Gorenstein equivalence follows from \cite[Proposition~3.9]{Yi95}.

If $\Lambda_0\lhd\Lambda_1$ with $\Lambda_1/\Lambda_0\cong\mathbb{Z}$, a lift $u$ of a generator gives $T=B[u^{\pm 1};\sigma]$, where $\sigma(b)=ubu^{-1}$ for $b\in B$. The noetherian property follows from Hilbert's basis theorem and Ore localization. The Auslander--Gorenstein property ascends to $B[u^{\pm 1};\sigma]$ by Theorem~\ref{thm:homological-tools}(4) and descends by Proposition~\ref{prop:gorenstein-descent}. Every left $T$-module $M$ has the exact relative resolution
\[
0\longrightarrow T\otimes_B M\xrightarrow{\ \delta\ } T\otimes_B M\longrightarrow M\longrightarrow 0,\qquad
\delta(t\otimes m)=tu\otimes u^{-1}m - t\otimes m.
\]
The relation $bu=u\sigma^{-1}(b)$ for $b\in B$ makes $\delta$ well-defined on the tensor product. Under the identification with $\bigoplus_{i\in\mathbb Z}M$ given by $u^i\otimes m\mapsto u^im$ in summand $i$, $\delta$ becomes the shift minus the identity, and the map to $M$ becomes summation. This gives exactness.
Since ${}_B T$ is a direct sum of copies of ${}_B B$ and $B$ is left noetherian, $\injdim_B T\le\injdim_B B$, so the long exact sequence gives $\injdim_T T\le\injdim_B B+1$. For the lower bound, injective $T$-modules restrict to injective $B$-modules, and $B$ is a direct summand of $T$ over $B$. For $V=k$, the $E_2$-page of \eqref{eq:smash-spectral-sequence} factors as $\Ext_{k\mathbb Z}^p(k,k\mathbb Z)\otimes\Ext_B^q(k,B)$. The resolution of $k$ given by multiplication by $z-1$, where $z$ generates $\mathbb Z$, gives $k$ in degree~$1$ and zero in all other degrees for the first factor. Thus the shift is $+1$ on both sides. Composing all steps completes Case~1.

\emph{Case 2: $K=U(\mathfrak{g})$ with $\dim_k\mathfrak{g}=c$.} Filter $A$ by placing $R$ in degree~$0$ and using the PBW filtration on $U=U(\mathfrak{g})$. Then $\gr A\cong R[z_1,\dots,z_c]$ is a polynomial ring over $R$ in central indeterminates, hence noetherian, and $A$ is noetherian. Writing $t$ for the Rees parameter, the Rees ring has a PBW filtration over $R[t]$ by length in the generators $tx$ for $x$ in a basis of $\mathfrak g$. Its associated graded ring is $R[t,z_1,\dots,z_c]$, so the Rees ring is noetherian on both sides. If $R$ is AG, then $\gr A$ is AG by repeated application of Theorem~\ref{thm:homological-tools}(4), and the filtered part of Theorem~\ref{thm:homological-tools}(4) transfers the Auslander condition to $A$ on both sides; conversely, AG descends from $A$ to $R$ by Proposition~\ref{prop:gorenstein-descent}.

Apply the spectral sequence \eqref{eq:smash-spectral-sequence} to an arbitrary left $A$-module $V$ with $M=A$. The spectral sequence exists for arbitrary $V$; the $\mathrm{FP}_{\infty}$ conditions enter the second-page factorization. The Chevalley--Eilenberg resolution of ${}_U k$ has length $c$. Since $A$ is free over $R$ on the left and direct sums of injectives over the left noetherian ring $R$ are injective, $\injdim_R A\le\injdim_R R$. Hence $E_2^{p,q}=0$ whenever $p>c$ or $q>\injdim_R R$. This yields $\injdim_A A\le\injdim_R R+c$. The lower bound follows from restriction of injectives and the splitting of $R\hookrightarrow A$ over $R$. For the augmentation module $V=k$, the factorization gives $\Ext_U^p(k,U)\otimes\Ext_R^q(k,R)$. To compute the first factor, filter the degree-$p$ cochains $\Hom_k(\bigwedge^p\mathfrak{g},U)$ by requiring values of PBW degree at most $n+p$ in filtration degree $n$. Multiplication terms of the differential preserve the filtration and bracket terms lower it. The associated graded complex is the dual Koszul complex over $S(\mathfrak{g})$, with cohomology $k$ in degree~$c$ and zero elsewhere. The cochain filtration is exhaustive and bounded below, so $\Ext_U^\bullet(k,U)$ has the same concentration and dimension. This gives the shift by $c$.

The calculations for the opposite smash products give the right-module inequalities and shifts. Both base Hopf algebras here are cocommutative, so their antipodes identify them with their opposite Hopf algebras. If $R$ is AS-Gorenstein with respect to the augmentation in dimension $d$, the shifted top groups for $A$ are one-dimensional and nonzero in degree $d+c$ on both sides. The upper bounds on injective dimension give equality with $d+c$, and the shifted vanishing gives the augmentation condition for $A$.
\end{proof}

\section{Explicit examples and further questions}\label{sec:boundaries}

We give examples of a nonsurjective antipode and of a base action with an infinite-dimensional cyclic submodule, then state two open questions.

The first construction gives a weakly finite prebraided tensor Hopf algebra whose antipode is not surjective in degree~$2$. The base antipode is injective and nonsurjective.

\begin{proposition}\label{prop:nonsurjective-antipode}
Let $K$ be any ordinary Hopf algebra whose antipode $S_K$ is injective and nonsurjective \textup{(}for instance, the free Hopf algebra on the matrix coalgebra $M_2(k)^*$ constructed by Takeuchi \cite[Theorem~11]{Tak71}, whose antipode Nichols proved to be injective and nonsurjective \cite{Nic78}\textup{)}. Let $X=K_{\ad}$ be $K$ regarded as an object of $\YD{K}$ with left coaction $\Delta_K$ and left adjoint action $h\cdot a=\sum h_1 a S_K(h_2)$, and let $R=T_k(X)$ be the connected graded tensor braided Hopf algebra with $X$ primitive for the canonical prebraiding of $\YD{K}$. Then $R$ is weakly finite and has infinite uniform dimension on both sides. It has an infinite-dimensional cyclic $K$-submodule, and its antipode $S_R$ is injective and nonsurjective.
\end{proposition}

\begin{proof}
Direct expansion verifies $X\in\YD{K}$. Write $c=c_{X,X}$ for the prebraiding on $X\otimes X$. Then $c(a\otimes b)=\sum a_1 b S_K(a_2)\otimes a_3 = U F(a\otimes b)$, where $F(a\otimes b)=\sum a_1 b\otimes a_2$ and $U(y\otimes a)=\sum y S_K(a_1)\otimes a_2$. Here $U$ is invertible and $(S_K\otimes 1)F(a\otimes b)=U(S_K(b)\otimes a)$. Injectivity of $S_K$ forces injectivity of $F$ and $c$. If $F$ were surjective, composing $F$ with the tensor flip would give the bijective canonical Galois map $\beta(a\otimes b)=\sum a_2\otimes a_1 b$ for $K^{\cop}$, yielding an antipode $T(a)=(\varepsilon_K\otimes 1)\beta^{-1}(a\otimes 1)$ for $K^{\cop}$ serving as a two-sided inverse to $S_K$, a contradiction. Thus $c$ is injective and nonsurjective. By Lemma~\ref{lem:3.2}, nonsurjectivity of $c$ forces an infinite-dimensional cyclic $K$-submodule of $X\subset R$.

As in Lemma~\ref{lem:3.2}, $R=T_k(X)$ is a weakly finite connected graded braided Hopf algebra for the canonical prebraiding. On $X^{\otimes n}$, the braided anti-multiplicative identity identifies $S_R$ with $(-1)^n$ times the composition of adjacent braidings reversing a word of length $n$. Thus $S_R$ is injective in every degree, while in degree~$2$ we have $S_R|_{X^{\otimes 2}}=c$, which is nonsurjective. Choose two linearly independent elements $a,b\in X$ and consider the words $ab^n a$ ($n\ge 0$). No word is a proper prefix or suffix of another. The right ideals $ab^n aR$ form an infinite direct sum, and so do the left ideals $Rab^n a$.
\end{proof}

In Proposition~\ref{prop:nonsurjective-antipode}, $S_K$ is nonsurjective, the $K$-action on $R$ has an infinite-dimensional cyclic submodule, and the left and right regular $R$-modules have infinite uniform dimension. Thus the example lies outside both parts of Theorem~\ref{thm:1.1}.

The second construction gives an infinite-dimensional cyclic $K$-submodule in a noetherian braided Hopf algebra of GK dimension~$4$ that is AS-Gorenstein with respect to the augmentation. The nontrivial braiding arises from adjoining an exterior generator to the integral Heisenberg group algebra.

\Needspace{8\baselineskip}
\begin{proposition}\label{prop:heisenberg}
Let $\Gamma=\langle a,h,t\mid t=[a,h]\text{ central}\rangle$ be the integral Heisenberg group, with the commutator convention $[a,h]=aha^{-1}h^{-1}$, and let $K=k[g^{\pm 1}]$ be the group algebra of the infinite cyclic group $\langle g\rangle$. Give $R=k\Gamma\otimes k[w]/(w^2)$ the $K$-coaction placing $k\Gamma$ in degree~$1$ and $w$ in degree~$g$, the $K$-action $g\cdot u=h u h^{-1}$ \textup{(}$u\in\Gamma$\textup{)} and $g\cdot w=-w$, coproduct $\Delta_R(u)=u\otimes u$ and $\Delta_R(w)=w\otimes 1+h^{-1}\otimes w$, counit $\varepsilon_R(u)=1$, $\varepsilon_R(w)=0$, and antipode $S_R(u)=u^{-1}$, $S_R(uw)=-hwu^{-1}$. Then:
\begin{enumerate}
\item[\textup{(1)}] $R$ is a braided Hopf algebra in $\YD{K}$ with nontrivial braiding $c_{R,R}(w\otimes a)=t^{-1}a\otimes w$;
\item[\textup{(2)}] $R$ is noetherian, of GK dimension~$4$, AS-Gorenstein with respect to the augmentation and Auslander--Gorenstein, with left and right injective dimensions~$3$;
\item[\textup{(3)}] the coaction coefficients generate $K$ as a Hopf algebra, and $K\cdot a$ is infinite-dimensional.
\end{enumerate}
\end{proposition}

\begin{proof}
Since $K$ is the group algebra of an abelian group and the $g$-action preserves degrees, $R\in\YD{K}$. In the braided tensor product,
\[
\Delta_R(w)\Delta_R(u)=wu\otimes u + h^{-1}(g\cdot u)\otimes wu = uw\otimes u + u h^{-1}\otimes uw = \Delta_R(u)\Delta_R(w)
\]
since $h^{-1}(g\cdot u)=u h^{-1}$, and the cross terms in $\Delta_R(w)^2$ cancel while $w^2=0$; coassociativity and the antipode axioms on the basis $\{u,uw\}$ are immediate. Because $w\ne 0$ has degree~$g$, the coefficients of the $K$-coaction on $R$ generate $K$ as a Hopf algebra. The elements $g^n\cdot a=h^n a h^{-n}=t^{-n}a$ for $n\in\mathbb{Z}$ are distinct group elements, so they give an infinite linearly independent subset of $K\cdot a$. The group algebra $k\Gamma$ is a noetherian skew Laurent extension of $k[a^{\pm1},t^{\pm1}]$ by $h$. To compute its GK dimension, use the normal forms $a^i h^j t^\ell$. A word of length at most $n$ in $a^{\pm1},h^{\pm1},t^{\pm1}$ has $|i|,|j|\le n$ and $|\ell|\le n^2+n$, since commuting an $a$ past an $h$ changes the central exponent by one. Conversely, if $|i|,|j|\le n$ and $|\ell|\le n^2$, write $\ell=nq+r$ with $|q|\le n$ and $|r|<n$. The identity $t^{nq}=[a^n,h^q]$ gives a word of length at most $7n$ for $a^i h^j t^\ell$. These bounds give growth of degree~$4$.

Write $D=k\Gamma$. By \cite[Theorem~3.4(iv)(a)]{Br26}, $D$ is Auslander--Gorenstein and AS-Gorenstein with respect to the augmentation in dimension~$3$, the Hirsch length of $\Gamma$. The map $\lambda\colon R\to D$, $\lambda(u+vw)=v$, is $D$-bilinear. The bases $1,w$ and $w,1$ are dual for the pairing $\lambda(xy)$, so $y\mapsto[x\mapsto\lambda(xy)]$ identifies $R$ with $\Hom_D({}_D R,{}_D D)$ as an $(R,D)$-bimodule. The pairing also gives the right-module version. The extension is free of finite rank on both sides, so $R$ is noetherian. Restriction of a projective $R$-resolution and coinduction adjunction therefore give
\begin{align*}
  \Ext_R^i(M,R)|_{D^{\op}}&\cong\Ext_D^i(M|_D,D),\\
  \Ext_{R^{\op}}^i(N,R)|_D&\cong\Ext_{D^{\op}}^i(N|_D,D)
\end{align*}
for left $R$-modules $M$ and right $R$-modules $N$. The upper bounds on the two injective dimensions follow from these isomorphisms. Taking the augmentation module gives the matching lower bounds and the two augmentation Ext conditions.

To check the left-module Auslander condition, let $M$ be finitely generated over $R$ and let $N\subseteq\Ext_R^i(M,R)$ be a right $R$-submodule. On restriction to $D$, $M$ is finitely generated and $N|_D$ is a right submodule of $\Ext_D^i(M|_D,D)$. Since $D$ is Auslander--Gorenstein, $\Ext_{D^{\op}}^j(N|_D,D)=0$ for $j<i$. The second coinduction isomorphism gives $\Ext_{R^{\op}}^j(N,R)=0$ for $j<i$. Interchanging the two sides proves the right-module condition. Finally, adjoining the central square-zero element $w$ leaves GK dimension equal to~$4$.
\end{proof}

\begin{remark}\label{rem:heisenberg-dimension-gap}
Let $\Gamma$ be as in Proposition~\ref{prop:heisenberg} and $H_r=k[\Gamma^r]\cong(k\Gamma)^{\otimes r}$ for $r\ge 1$. Every finite-index subgroup of $\Gamma^r$ contains powers of $a$ and $h$ in the first factor whose commutator has infinite order, so $H_r$ is non-PI \cite[Corollaries~5.3.8 and~5.3.10]{Pa77}. Since $k\Gamma=H_1$ embeds in both $R$ and its bosonization in Proposition~\ref{prop:heisenberg}, both of those algebras are non-PI. By \cite[Theorem~3.4(iv)(a)]{Br26}, $\injdim_{H_r}H_r=\injdim_{H_r^{\op}}H_r=3r$ and $j_{H_r}(k)=3r$. The lower central series of $\Gamma^r$ has successive ranks $2r$ and $r$, giving $\GKdim_k H_r=2r+2r=4r$ by the Bass--Guivarc'h formula as stated in \cite[Theorem~3.4(iv)(d)]{Br26}. In this case the same value follows by taking tensor powers of a generating subspace $U\subseteq k\Gamma$ containing $1$, since $(U^{\otimes r})^n=(U^n)^{\otimes r}$ and the growth of $U^n$ is of order $n^4$. Thus with the trivial base $K=k$, the non-PI algebras $H_r$ have $\GKdim_k H_r-\injdim_{H_r}H_r=\GKdim_k H_r-\injdim_{H_r^{\op}}H_r=r$ and fail the GK-Cohen--Macaulay equality on the trivial module by the same gap.
\end{remark}

\begin{remark}\label{rem:finite-base-brown-goodearl}
Fix a field $k$ and consider all finite-dimensional base Hopf algebras $K$ and all noetherian braided Hopf algebras $R\in\YD{K}$. The resulting Auslander--Gorenstein question and the AS-Gorenstein question with respect to the augmentation are equivalent, respectively, to the corresponding ordinary Brown--Goodearl questions. Taking $K=k$ gives one direction. In the other direction, $A=R\#K$ is noetherian because it is free of finite rank over $R$ on both sides. Proposition~\ref{prop:gorenstein-descent} gives Auslander--Gorenstein descent. If $A$ is AS-Gorenstein with respect to the augmentation in dimension $d$, apply \eqref{eq:smash-spectral-sequence} with $V=k$ and $M=A$ on both sides. The $E_2$-page factors and has a single column $p=0$, since a finite-dimensional Hopf algebra is Frobenius and has a one-dimensional space of integrals on each side. Thus the augmentation Ext groups of $R$ have the same dimensions as those of $A$ in every degree. Restriction of injectives and the separate $R$-module splittings give self-injective dimension at most $d$ on each side. The nonzero groups in degree~$d$ give equality, proving the augmentation condition for $R$.
\end{remark}

\begin{samepage}
\subsection*{Further questions}
The results of this paper motivate two further questions.

\begin{enumerate}
\item[(1)] Fix a Hopf algebra $K$ and let $R$ be a braided Hopf algebra in $\YD{K}$. Assume that either $S_K$ is bijective or the $K$-action on $R$ is locally finite. Is $S_R$ bijective whenever either regular module of $R$ has finite uniform dimension? Under the same base and action hypotheses, does one-sided noetherianity imply noetherianity on the other side? For $K=k$, Sciandra's theorem and its corollary give affirmative answers \cite[Theorem~6.1 and Corollary~6.2]{Sc26}.

\item[(2)] Fix $K$ and a noetherian PI braided Hopf algebra $R\in\YD{K}$ with nonnoetherian bosonization $R\#K$. Must $R$ be Auslander--Gorenstein and satisfy both AS-Gorenstein conditions in Definition~\ref{def:2.2}? The AS-Gorenstein theorem of Wu and Zhu applies when $R$ is finitely generated as a $k$-algebra \cite{WZ26}. If one allows a different base $K'$ and the same augmented algebra admits a braided Hopf algebra realization over $K'$ with noetherian PI bosonization, all these conditions already follow from Theorem~\ref{thm:gorenstein-bosonizations}(2) for that realization.
\end{enumerate}
\end{samepage}

\section*{Acknowledgments and declarations}

The authors would like to thank Tiancheng Qi for his valuable comments. The authors used self-developed AI agents in the course of their research to explore mathematical ideas, examine arguments, check proofs, and identify relevant literature. OpenAI's GPT-6.2 was used in the preparation and revision of the manuscript, including language editing and proofreading. The authors have checked all mathematical arguments and references, revised the manuscript, and take full responsibility for its contents.

\end{document}